\ifdefined\pdfoutput\pdfoutput=1\fi
\documentclass[11pt]{article}
\usepackage[british]{babel}
\usepackage[T1]{fontenc}
\usepackage[utf8]{inputenc}
\usepackage{lmodern}
\usepackage{amsmath,amssymb,bm,mathtools}
\usepackage[margin=25mm]{geometry}
\usepackage[numbers,sort&compress]{natbib}
\usepackage{graphicx}
\usepackage{booktabs}
\usepackage{multirow}
\usepackage{placeins}
\usepackage[hidelinks]{hyperref}

\setkeys{Gin}{scale=1.1}

\hypersetup{pdftitle={A boundary-based Green-Lagrange strain measure for geometrically nonlinear hybrid virtual elements on polygonal meshes}, pdfauthor={Francesco S. Liguori, Antonio Madeo}}

\newcommand{\vc}[1]{\bm{#1}}
\newcommand{\T}{\mathsf{T}}
\newcommand{\I}{\vc{I}}
\newcommand{\sym}{\operatorname{sym}}
\newcommand{\tr}{\operatorname{tr}}
\newcommand{\Div}{\operatorname{Div}}
\newcommand{\dd}{\mathrm{d}}
\newcommand{\av}[1]{\overline{#1}}
\newcommand{\mh}[1]{\hat{#1}}
\newcommand{\ck}[1]{\check{#1}}
\newcommand{\tl}[1]{\tilde{#1}}
\newcommand{\bx}{\vc{x}}
\newcommand{\bX}{\vc{X}}
\newcommand{\bu}{\vc{u}}
\newcommand{\bF}{\vc{F}}
\newcommand{\bE}{\vc{E}}
\newcommand{\bS}{\vc{S}}
\newcommand{\bn}{\vc{n}}
\newcommand{\bH}{\vc{H}}
\newcommand{\bB}{\vc{B}}
\newcommand{\bG}{\vc{G}}
\newcommand{\bbet}{\vc{\beta}}
\newcommand{\bq}{\vc{q}}
\newcommand{\EG}{\vc{E}_\Gamma}
\newcommand{\Es}{\vc{E}^{*}_{\Gamma}}

\title{A boundary-based Green--Lagrange strain measure for geometrically nonlinear hybrid virtual elements on polygonal meshes}
\author{Francesco S. Liguori\thanks{Corresponding author: \texttt{francesco.liguori@unical.it}}\quad and\quad Antonio Madeo\\[2mm]
{\normalsize DIMES, University of Calabria, 87036 Rende (Cosenza), Italy}}
\date{}

\begin{document}

\maketitle

\begin{abstract}
Hybrid virtual elements combine a displacement on the element boundary with divergence-free polynomial stresses. The work of such stresses on a strain linear in the deformation gradient reduces to edge integrals, so that linear elements need neither an interior displacement nor stabilisation. The Green--Lagrange strain is quadratic in the gradient, and the work of its quadratic part depends on the element interior. Virtual elements for large displacements have so far been corotational or have used projected gradients with a stabilisation or interior quadrature. This paper proposes a Green--Lagrange strain measure computed from the boundary of a polygonal element. The deformation gradient is split into its mean, affine part and remainder. The first two are computed from the edges through the enhanced virtual element spaces. Only the products of the remainder with itself and with the affine part are discarded. Therefore, the work of the measure on stress modes of any degree reduces exactly to edge integrals, without stabilisation. The measure is objective, exact for homogeneous deformations and third-order accurate. The generalised strains are quadratic in the nodal positions and the mixed energy is cubic, unlike in corotational formulations. On four- and five-vertex elements the measure gives the same element as the full Green--Lagrange strain of the projected gradient. Patch tests, an order test and benchmarks on quadrilateral, polygonal and cut-grid meshes are analysed, with a corotational Biot measure and classical finite elements for comparison. The measure is presented for plane stress and can be extended to three-dimensional and solid-shell elements.

\end{abstract}

\section{Introduction}
\label{sec:intro}

The virtual element method~\cite{daVeiga2013} has brought Galerkin approximations to meshes of arbitrary polygons. Such meshes are useful in many applications. In fracture problems the elements can be cut along the path of the crack without remeshing~\cite{NguyenThanh2018,Hussein2019}, in explicit dynamics non-convex elements can be used~\cite{Park2019}, and a domain of complex shape can be meshed by cutting a regular grid with its boundary~\cite{Rangarajan2026}. Polygonal finite elements are defined on the same meshes with generalised barycentric shape functions~\cite{Chi2015}. In the virtual element method the displacement is known on the element boundary, the shape functions are never evaluated inside the element, and the element operators follow from the boundary degrees of freedom through projections onto polynomials~\cite{ABLS_part_I}. In the standard form of the method, however, the projection leaves part of the deformation uncontrolled, and a stabilisation term with no counterpart in the continuum problem is added to the discrete energy~\cite{BeiraodaVeiga2017}. Formulations without stabilisation either enrich the projection spaces~\cite{DALTRI21,CHEN2023a,Berrone2023,XU2024} or start from mixed principles of Hellinger--Reissner~\cite{Artioli2017,Artioli2018,ChenSukumar2024} and Hu--Washizu type~\cite{Lamperti2023}. Among the latter, the hybrid virtual element method (HVEM)~\cite{LMMS.CMAME.2024} takes up the idea of the hybrid stress elements of Pian~\cite{Pian1964,Pian1984}, which are free of spurious modes and locking when the stress modes control all the deformation modes of the element~\cite{Madeo2012,Madeo2014,Madeo2021}. It combines a polynomial displacement on the boundary with divergence-free polynomial stress modes, whose work on a strain linear in the displacement gradient reduces to edge integrals. It has been applied to elastoplasticity~\cite{LIGUORI2024117281}, shakedown analysis~\cite{LIGUORI2025118075}, thick plates~\cite{LMMGS.CMAME.2025} and shells with drilling rotations~\cite{LMMS.shell}, always with linear kinematics, and to transient infiltration in variably saturated soils~\cite{Liguori2026}.

In finite elements, geometrically nonlinear problems are treated with two main descriptions. In the corotational description~\cite{Felippa2005,CrisfieldMoita1996,Battini2008} a linear element is embedded in a frame that follows its rigid rotation. Any linear element can thus be reused unchanged, and the large rotations are described by the corotational frame. The rotation, however, has to be extracted from the nodal displacements and consistently linearised, and the strains and the energy are no longer polynomials in the displacements~\cite{GARCEA2009377}. The total Lagrangian description based on the Green--Lagrange strain requires no extraction of rotations. The strains are quadratic in the displacements, and the element operators are computed once in the reference configuration. In mixed and hybrid elements, whose stresses are independent of the displacements, the energy is then a cubic polynomial~\cite{Sze2002,LLMG.CMAME.2018,LZM.IJNME.2024}. The fourth-order terms of displacement formulations vanish, which simplifies buckling and post-buckling analyses and, in particular, the asymptotic analysis of Koiter~\cite{CasciaroIniziale,GARCEA1999137,MAGISANO2016296}. The work of the quadratic part of the strain, however, depends on the displacement inside the element.

In virtual elements the displacement is not known inside the element, and the work of the Green--Lagrange strain cannot be computed directly. The first formulations for finite strains~\cite{Chi2017,wriggers2017,vanHuyssteen2020} evaluate the energy on the mean gradient, which controls only the constant strains, and add a stabilisation. The calibration of this term depends on the current state of the material and decides whether the response shows spurious modes or excessive stiffness~\cite{Chi2017,wriggers2017}. Formulations of this kind have been extended to elastoplasticity~\cite{WRIGGERS2017CMAME} and elastodynamics~\cite{Cihan2020}. The stabilisation-free versions project the gradient onto polynomials of higher degree on enhanced spaces and integrate the energy by quadrature inside the element, with a degree of the projection that grows with the number of vertices~\cite{Berrone2023,Xu2023,XPW2025}. They have also been applied to contact~\cite{XuWriggers2026}. Corotational virtual elements~\cite{Yaw2024IJNME,Nale2024} keep the element operators on the boundary, with the non-polynomial kinematics of the rotating frame. Hybrid finite elements use either a corotational frame~\cite{Liguori2021} or a displacement interpolated inside the element~\cite{Sze2002,LZM.IJNME.2024}, which is not available in polygonal virtual elements.

This paper proposes a Green--Lagrange strain measure computed from the boundary of a polygonal element, and with it a total Lagrangian hybrid virtual element (HVE). The deformation gradient is split into its mean over the element, its affine part and a remainder. The mean follows from the divergence theorem, as in the linear element. The affine part follows from an integration by parts, whose only interior datum, the zeroth moment of the displacement, is taken from the enhanced virtual element spaces~\cite{Ahmad2013}. Only the products of the remainder with itself and with the affine part are discarded, and the work of the resulting measure on divergence-free polynomial stresses is computed exactly from the edges, without stabilisation. The measure retains the stiffness of the linear element in the undeformed configuration, is objective and reproduces homogeneous deformations exactly, and with the exact trace and zeroth moment its error is of third order in the element size. Its generalised strains are quadratic in the nodal positions, so that the HVE has the structure of a total Lagrangian finite element, with a cubic mixed energy. On polygons with four and five vertices the resulting element coincides with that of the full Green--Lagrange strain of the projected gradient.

The measure is applied to plane problems of Saint Venant--Kirchhoff materials under boundary loads, with the published HVE for plane elasticity~\cite{LMMS.CMAME.2024} and its stress modes written in local coordinates that follow the rigid rotation and the elongation of the element. A Biot measure in the polar frame of the mean gradient, which reproduces the kinematics of corotational elements, is implemented in the same discretisation for comparison. The formulation is assessed first by patch tests and by a test of the order of the measure on single elements, then by classical benchmarks on quadrilateral, distorted and polygonal meshes. The last test, on tapered columns with many holes, uses meshes obtained by cutting a regular grid, with small and non-convex polygons along the holes, and demonstrates the meshing flexibility of polygonal elements.

The paper is organised as follows. Section~\ref{sec:model} recalls the continuous, geometrically nonlinear problem in total Lagrangian form and the Hellinger--Reissner functional. Section~\ref{sec:hvem} describes the HVE and the difficulty posed by the Green--Lagrange strain, and Section~\ref{sec:measure} derives the boundary-based measure and its properties. Section~\ref{sec:solution} describes the solution of the nonlinear equations. Section~\ref{sec:tests} reports the numerical tests, while conclusions are drawn in Section~\ref{sec:conclusions}.

\section{Governing equations}
\label{sec:model}

This section states the membrane problem in total Lagrangian form and formulates it as the stationarity of the Hellinger--Reissner functional~\cite{Wriggers2008,Sze2002,LZM.IJNME.2024}.

\subsection{Kinematics, equilibrium and constitutive law}
Let $\Omega\subset\mathbb{R}^2$ be the reference configuration of a membrane of constant thickness $t$, with boundary $\Gamma$ and outward unit normal $\bn$. The displacement is prescribed on the part $\Gamma_u$ of the boundary and the traction on the part $\Gamma_p$. All the quantities refer to the reference configuration. A material point $\bX$ is mapped to the current position $\bx$, and the deformation gradient and the Green--Lagrange strain are
\begin{equation}
\begin{gathered}
\bx(\bX)=\bX+\bu(\bX),\qquad \bF=\nabla\bx=\I+\nabla\bu,\\
\bE(\bu)=\tfrac12\big(\bF^\T\bF-\I\big)=\sym\nabla\bu+\tfrac12\nabla\bu^\T\nabla\bu,
\end{gathered}
\label{eq:GL}
\end{equation}
where $\bu$ is the displacement and $\nabla$ the gradient with respect to $\bX$. The tensor product $\vc{a}\otimes\vc{b}$ has components $a_ib_j$, the double contraction is $\vc{A}:\vc{B}=A_{ij}B_{ij}$, with summation over repeated indices, and $\sym\vc{A}$ is the symmetric part of $\vc{A}$. The second Piola--Kirchhoff stress $\bS$ is work-conjugate to $\bE$, and $\bF\bS$ is the first Piola--Kirchhoff stress. In the absence of body forces the equilibrium equations and the boundary conditions read
\begin{equation}
\left\{
\begin{aligned}
&\Div(\bF\bS)=\vc{0} && \text{in }\Omega,\\
&(\bF\bS)\,\bn=\lambda\,\bar{\vc{p}} && \text{on }\Gamma_p,\\
&\bu=\bar{\bu} && \text{on }\Gamma_u,
\end{aligned}\right.
\label{eq:equilibrium}
\end{equation}
where $\bar{\vc{p}}$ is a reference traction per unit reference length and thickness and $\lambda$ is a load multiplier. The material is of Saint Venant--Kirchhoff type in plane stress, with Young's modulus $E$ and Poisson's ratio $\nu$,
\begin{equation}
\bS=\mathbb{C}:\bE,\qquad
\mathbb{C}^{-1}:\bS=\frac{(1+\nu)\,\bS-\nu\,(\tr\bS)\,\I}{E}.
\label{eq:constitutive}
\end{equation}

\subsection{Hellinger--Reissner functional}
The discretisation is based on the two-field Hellinger--Reissner principle~\cite{Wriggers2008}, in which the displacement, with $\bu=\bar{\bu}$ on $\Gamma_u$, and the symmetric stress $\bS$ are independent fields. The functional is
\begin{equation}
\Pi(\bu,\bS)=W_{\mathrm{int}}(\bu,\bS)-U_c(\bS)-\lambda\,W(\bu),
\label{eq:HR}
\end{equation}
where the work of the stress on the strain, the complementary energy and the work of the loads are
\begin{equation}
\begin{gathered}
W_{\mathrm{int}}(\bu,\bS)=\int_\Omega\bS:\bE(\bu)\;t\,\dd\Omega,\qquad
U_c(\bS)=\frac12\int_\Omega\bS:\mathbb{C}^{-1}:\bS\;t\,\dd\Omega,\\
W(\bu)=\int_{\Gamma_p}\bar{\vc{p}}\cdot\bu\;t\,\dd s .
\end{gathered}
\label{eq:WU}
\end{equation}
Stationarity with respect to the stress gives the constitutive equation in weak form. Conversely, the stationarity condition with respect to the displacement is the principle of virtual work, which after integration by parts returns the equilibrium equations and the natural boundary condition of Eq.~\eqref{eq:equilibrium}.

\section{Hybrid virtual element discretisation}
\label{sec:hvem}

This section describes the HVE. The displacement is defined only on the element boundaries, and the stress is interpolated in each element by divergence-free polynomial modes. The element operators are then computed from the boundary, and in the linear case they give the published linear element. The section closes with the reason why the work of the Green--Lagrange strain cannot be computed in the same way.

\subsection{Mesh and element geometry}
\begin{figure}[!htbp]
\centering
\includegraphics{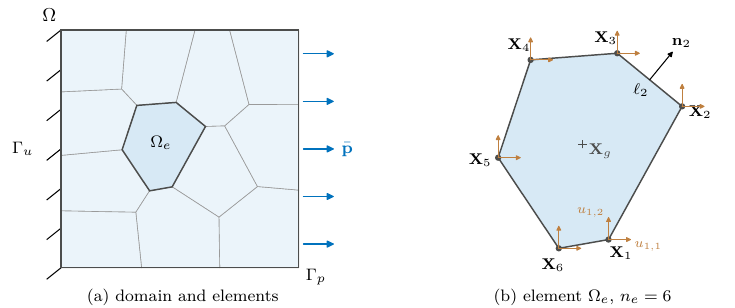}
\caption{Hybrid virtual element: (a) domain divided into polygonal elements; (b) element $\Omega_e$ with its vertices, the length and outward normal of an edge, and the nodal degrees of freedom.}
\label{fig:element}
\end{figure}

The domain is partitioned into non-overlapping polygons $\Omega_e$, $e=1,\dots,n_{el}$, with straight edges (Fig.~\ref{fig:element}). Element $e$ has $n_e$ vertices $\bX_k$, numbered counter-clockwise, area $A_e$ and boundary $\Gamma_e$. Edge $k$ joins $\bX_k$ and $\bX_{k+1}$, with indices modulo $n_e$, and has length $\ell_k$ and outward unit normal $\bn_k$. Non-convex elements and collinear consecutive vertices are admitted. The degrees of freedom are the displacements $\bu_k$ of the vertices, collected in the global vector $\bq$. The element vector $\bq_e$, with $2n_e$ components, is extracted by the Boolean operator $\mathcal{A}_e$ as $\bq_e=\mathcal{A}_e\bq$, as usual in finite elements. The current vertex positions are $\bx_k=\bX_k+\bu_k$.

\subsection{Displacement approximation}
The displacement is defined only on the element boundary, where it is linear along each edge, as
\begin{equation}
\bu_h=\sum_{k=1}^{n_e}N_k\,\bu_k\qquad\text{on }\Gamma_e,
\label{eq:uboundary}
\end{equation}
with $N_k$ the hat function of vertex $k$, linear on the two edges that meet at the vertex and zero on the others. The trace is continuous between adjacent elements and reproduces affine displacement fields. As in the virtual element method~\cite{daVeiga2013,LMMS.CMAME.2024}, the displacement inside the element is not specified and the element operators use only the trace. Any field with this trace is called an \emph{extension} of the trace.

\subsection{Divergence-free stress approximation}
In each element the stress is interpolated independently as
\begin{equation}
\bS_h(\bX)=\sum_{i=1}^{n_\beta}\beta_i\,\bS_i(\bX),\qquad \Div\bS_i=\vc{0}\ \text{in }\Omega_e,
\label{eq:Sinterp}
\end{equation}
where the modes $\bS_i$ are symmetric polynomial tensors and the parameters $\beta_i$ form the vector $\bbet_e$. The zero divergence is a property of the interpolation and allows the work of the modes to be written on the boundary, while the equilibrium of the geometrically nonlinear problem is enforced weakly by the discrete functional.

The modes are generated in local coordinates that follow the rigid rotation and the elongation of the element,
\begin{equation}
\begin{pmatrix}r\\ s\end{pmatrix}=\frac{\vc{Q}_e^\T\vc{U}_e^{-1}(\bX-\bX_g)}{\sqrt{A_e}},\qquad
\vc{Q}_e=\begin{pmatrix}\cos\varphi_e&-\sin\varphi_e\\ \sin\varphi_e&\cos\varphi_e\end{pmatrix},\qquad
\bX_g=\frac1{n_e}\sum_k\bX_k.
\label{eq:localframe}
\end{equation}
The angle $\varphi_e$ is the rotation of the element with respect to the regular polygon with $n_e$ sides, area $A_e$, centre $\bX_g$ and edge 1 parallel to $X_1$. It is computed from the mean gradient $\vc{F}_r$ of the map that takes the vertices $\bX^r_k$ of the regular polygon into those of the element and is linear along the edges,
\begin{equation}
\begin{gathered}
\vc{F}_r=\frac1{A_e}\sum_k\bX_k\otimes\vc{g}^r_k,\qquad
\vc{g}^r_k=\tfrac12\big(\ell^r_{k-1}\bn^r_{k-1}+\ell^r_k\bn^r_k\big),\\
\varphi_e=\operatorname{atan2}\big(F_{r,21}-F_{r,12},\,F_{r,11}+F_{r,22}\big),
\end{gathered}
\end{equation}
where $\ell^r_k$ and $\bn^r_k$ are the lengths and outward normals of the edges of the regular polygon. This is the finite-rotation form of the mean rotation used for the drilling rotation of the HVE for shells~\cite{LMMS.shell}. The symmetric tensor $\vc{U}_e=\vc{J}_e^{1/2}/(\det\vc{J}_e)^{1/4}$ has unit determinant, where $\vc{J}_e$ is the tensor of the second moments of area about the centroid. It stretches the coordinates along the principal axes of inertia, so that the local coordinates of an elongated element have the same range in the two directions, and it is the identity for a regular polygon. The scaling by $\sqrt{A_e}$ improves the conditioning.

The symmetric, divergence-free, homogeneous polynomial tensors of degree $p$ form a space of dimension $p+3$, for which hierarchical bases $\mathcal{N}_p$ were constructed in~\cite{LMMS.CMAME.2024,LIGUORI2024117281,LMMGS.CMAME.2025}. In the Voigt ordering $(S_{rr},S_{ss},S_{rs})$ the first two are
\begin{equation}
\mathcal{N}_0=\I_3,\qquad
\mathcal{N}_1=\begin{pmatrix}s&0&0&-r\\0&r&-s&0\\0&0&r&s\end{pmatrix}.
\end{equation}
The modes are transformed to the global frame as $\bS_i=\vc{U}_e\vc{Q}_e\,\bS_i^{loc}\,\vc{Q}_e^\T\vc{U}_e$, which preserves the zero divergence because $\vc{U}_e\vc{Q}_e$ is constant in the element.

A necessary condition for the absence of spurious kinematic modes is that $n_\beta$ is at least $2n_e-3$, the number of deformation modes of the element. Following~\cite{LMMS.CMAME.2024}, the \emph{iso-stable} interpolation of Table~\ref{tab:modes} uses exactly $2n_e-3$ modes up to $n_e=9$, chosen hierarchically among those of lowest degree, and complete bases on elements with more vertices. The modes are constant on triangles, affine on elements with four and five vertices, and of degree two to five on the others. The bases $\mathcal{N}_4$ and $\mathcal{N}_5$ are derived from the Airy functions $r^ms^{p+2-m}$, $m=0,\dots,p+2$.

On rectangles the quadrilateral coincides with the element of Pian and Sumihara~\cite{Pian1984}. For $n_e=4$ and for $n_e=6$ to $9$ the selected modes are not complete in their degree, and the element depends on the orientation of the local frame. A cyclic renumbering of the vertices rotates $\varphi_e$ by $2\pi/n_e$, and the vertex numbering of the mesh is used without change. Up to $n_e=8$ the modes are those of the published linear element~\cite{LMMS.CMAME.2024}, here written in the local coordinates of Eq.~\eqref{eq:localframe}, and the rows for $n_e=9$ to $18$ extend it.

\begin{table}[t]
\centering
\caption{Stress modes of an element with $n_e$ vertices, from~\cite{LMMS.CMAME.2024} up to $n_e=8$, in Voigt form $(S_{rr},S_{ss},S_{rs})$ and local coordinates of Eq.~\eqref{eq:localframe}.}
\label{tab:modes}
\footnotesize
\begin{tabular}{ccl}
\toprule
$n_e$ & $n_\beta$ & modes\\
\midrule
3 & 3 & $\mathcal{N}_0$\\[2pt]
4 & 5 & $\mathcal{N}_0$, $(s,0,0)^\T$, $(0,r,0)^\T$\\[2pt]
5 & 7 & $\mathcal{N}_0$, $\mathcal{N}_1$\\[2pt]
6 & 9 & $\mathcal{N}_0$, $\mathcal{N}_1$, $(r^2+s^2,\ s^2-r^2,\ -2rs)^\T$, $(2rs,\ -2rs,\ r^2-s^2)^\T$\\[2pt]
7 & 11 & $\mathcal{N}_0$, $\mathcal{N}_1$, $(s^2,0,0)^\T$, $(0,r^2,0)^\T$, $(0,-2rs,r^2)^\T$, $(-2rs,0,s^2)^\T$\\[2pt]
8 & 13 & as $n_e=7$, and $(s^3,0,0)^\T$, $(0,r^3,0)^\T$\\[2pt]
9 & 15 & as $n_e=8$, and $(0,-3r^2s,r^3)^\T$, $(-3rs^2,0,s^3)^\T$\\[2pt]
10 & 18 & as $n_e=9$, and $(-r^2/2,-s^2/2,rs)^\T$, $(-r^3/3,-rs^2,r^2s)^\T$, $(-r^2s,-s^3/3,rs^2)^\T$\\[2pt]
11--14 & 25 & $\mathcal{N}_0$, $\mathcal{N}_1$, $\mathcal{N}_2$, $\mathcal{N}_3$, $\mathcal{N}_4$\\[2pt]
15--18 & 33 & $\mathcal{N}_0$, $\mathcal{N}_1$, $\mathcal{N}_2$, $\mathcal{N}_3$, $\mathcal{N}_4$, $\mathcal{N}_5$\\
\bottomrule
\end{tabular}
\end{table}

\subsection{Discrete functional and element operators}
Inserting Eqs.~\eqref{eq:uboundary} and~\eqref{eq:Sinterp} in the functional of Eq.~\eqref{eq:HR} gives
\begin{equation}
\Pi_h(\bq,\bbet)=\sum_{e=1}^{n_{el}}\Big(\bbet_e^\T\,\vc{e}(\bq_e)-\tfrac12\,\bbet_e^\T\bH_e\bbet_e\Big)-\lambda\,\vc{p}^\T\bq,\qquad
e_i(\bq_e)=\int_{\Omega_e}\bS_i:\bE\;t\,\dd\Omega,
\label{eq:HRe}
\end{equation}
where the \emph{generalised strain} $e_i$ is the work of mode $i$ on the strain, $\bH_e$ is the flexibility of the element, and the load vector $\vc{p}$, assembled from the integrals of $N_k\bar{\vc{p}}\,t$ on $\Gamma_p$, involves only the trace.

The integrals of polynomials over the element are written on the edges with the divergence theorem~\cite{Chin2015}. A function $f$ that is homogeneous of degree $q$ in the coordinates relative to $\bX_g$ satisfies
\begin{equation*}
\Div\big[(\bX-\bX_g)\,f\big]=(2+q)\,f .
\end{equation*}
Its integral over the element is therefore
\begin{equation}
\int_{\Omega_e}f\,\dd\Omega=\frac{1}{2+q}\sum_{k=1}^{n_e}d_k\int_{\bX_k}^{\bX_{k+1}}f\,\dd s ,\qquad
d_k=(\bX_k-\bX_g)\cdot\bn_k ,
\label{eq:homint}
\end{equation}
where $d_k$ is the signed distance of $\bX_g$ from edge $k$.
The edge integrals are integrals of polynomials along straight segments and are evaluated exactly. The formula holds for non-convex elements. The modes of Table~\ref{tab:modes} are homogeneous, of degree $p_i$, and the flexibility is
\begin{equation}
H_{ij}=\int_{\Omega_e}\bS_i:\mathbb{C}^{-1}:\bS_j\;t\,\dd\Omega=\frac{t}{2+p_i+p_j}\sum_{k=1}^{n_e}d_k\int_{\bX_k}^{\bX_{k+1}}\bS_i:\mathbb{C}^{-1}:\bS_j\,\dd s ,
\label{eq:eH}
\end{equation}
symmetric, positive definite and computed once for each element. The same formula gives the area $A_e$ and the centroid $\bX_c$.

Let $\bx$ be any extension of the trace of the position. Since the modes are symmetric and divergence-free, the divergence theorem gives
\begin{equation}
\begin{aligned}
\int_{\Omega_e}\nabla\bx\,\bS_i\;t\,\dd\Omega&=\int_{\Gamma_e}\bx\otimes\bS_i\bn\;t\,\dd s=\sum_k\bx_k\otimes\vc{t}_{i,k},\\
\int_{\Omega_e}\nabla\bx\,\dd\Omega&=\int_{\Gamma_e}\bx\otimes\bn\,\dd s=\sum_k\bx_k\otimes\vc{g}_k ,
\end{aligned}
\label{eq:identities}
\end{equation}
with the boundary operators
\begin{equation}
\vc{g}_k=\int_{\Gamma_e}N_k\,\bn\,\dd s=\tfrac12\big(\ell_{k-1}\bn_{k-1}+\ell_k\bn_k\big),\qquad
\vc{t}_{i,k}=\int_{\Gamma_e}N_k\,\bS_i\bn\;t\,\dd s .
\label{eq:boundaryops}
\end{equation}
These integrals depend only on the trace, and the same identities hold for the reference position and for the displacement. The vectors $\vc{t}_{i,k}$ are the nodal forces equivalent to the tractions of mode $i$ and are integrated exactly on each edge. Written for the current and the reference position, Eq.~\eqref{eq:identities} gives
\begin{equation}
\av{\bF}=\frac1{A_e}\sum_k\bx_k\otimes\vc{g}_k,\qquad
\vc{T}_i=\sum_k\bx_k\otimes\vc{t}_{i,k},\qquad
\av{\vc{P}}_i=\sum_k\bX_k\otimes\vc{t}_{i,k},
\label{eq:Fbar}
\end{equation}
which are the mean deformation gradient of the element, the integral of the first Piola--Kirchhoff stress of mode $i$ and the integral of the mode. The operators $\vc{g}_k$, $\vc{t}_{i,k}$ and $\av{\vc{P}}_i$ depend only on the reference geometry and are computed once.

\subsubsection{Linear hybrid virtual element}
In the geometrically linear case $\bE\simeq\sym\nabla\bu$, and the first of Eqs.~\eqref{eq:identities}, written for the displacement, gives $e_i=\sum_k\vc{t}_{i,k}\cdot\bu_k$. Stationarity of Eq.~\eqref{eq:HRe} with respect to $\bbet_e$ then gives
\begin{equation}
\vc{e}=\mh{\bB}_e\bq_e,\qquad
\bbet_e=\bH_e^{-1}\mh{\bB}_e\bq_e,\qquad
\vc{K}_e=\mh{\bB}_e^\T\bH_e^{-1}\mh{\bB}_e ,
\label{eq:Klinear}
\end{equation}
where the compatibility operator $\mh{\bB}_e$ has the components $\mh{B}_{i,kI}=t_{i,k,I}$ and $\vc{K}_e$ is the element stiffness matrix. With the modes of Table~\ref{tab:modes} this is the linear HVE of~\cite{LMMS.CMAME.2024}, written in the local coordinates of Eq.~\eqref{eq:localframe}. No stabilisation is required when $\mh{\bB}_e$ has rank $2n_e-3$. The count $n_\beta\geq2n_e-3$ does not guarantee this rank. On a triangle with four further vertices on one edge, for instance, the tractions of modes of degree two are quadratic along that edge and cannot control all the hat functions of its vertices. The rank is therefore checked numerically on every element of every mesh.

\subsection{Discrete equations}
For a given strain measure, $\vc{e}(\bq_e)$ defines the Jacobian and the geometric matrix
\begin{equation}
\bB_e(\bq_e)=\frac{\partial\vc{e}}{\partial\bq_e},\qquad
\bG_e(\bq_e,\bbet_e)=\sum_{i=1}^{n_\beta}\beta_i\,\frac{\partial^2e_i}{\partial\bq_e^2}.
\label{eq:BG}
\end{equation}
The first variation of Eq.~\eqref{eq:HRe} vanishes for all $\delta\bbet_e$ and all admissible $\delta\bq$ if and only if
\begin{align}
&\vc{e}(\bq_e)-\bH_e\bbet_e=\vc{0}, && e=1,\dots,n_{el}, \label{eq:compat}\\
&\sum_e\mathcal{A}_e^\T\,\bB_e(\bq_e)^\T\bbet_e=\lambda\,\vc{p}. && \label{eq:equil}
\end{align}
Eq.~\eqref{eq:compat} is the weak form of the constitutive equation in each element. Eq.~\eqref{eq:equil} is the discrete principle of virtual work, with the internal forces $\bB_e^\T\bbet_e$ of the elements. For varying $\lambda$ the two equations define the equilibrium path.

\subsection{The work of the Green--Lagrange strain}
With the Green--Lagrange strain the generalised strain $e_i$ is the work of the mode on $\sym\nabla\bu+\frac12\nabla\bu^\T\nabla\bu$. The linear part is still given by Eq.~\eqref{eq:identities}. The quadratic part is the work of a product of interior gradients, whose density is not a divergence. Its value changes with the extension of the trace and cannot be computed without an interior displacement.

\section{A boundary-based Green--Lagrange strain measure}
\label{sec:measure}

This section derives the proposed strain measure. The deformation gradient of an extension of the trace is split into its mean, the affine part of its fluctuation and a remainder. The mean and the affine part are computed from the boundary, and the measure discards only the higher-order contributions of the remainder. Its generalised strains are quadratic forms of the nodal positions with constant coefficients. The section then includes the body forces, shows the equivalence with the projected-gradient element on elements with four and five vertices, lists the properties of the measure and defines the Biot measure used for comparison.

\subsection{Split of the deformation gradient}
\label{sec:split}
Let $\bF$ be the gradient of an extension of the trace and $\av{\bF}$ its mean over the element, given by Eq.~\eqref{eq:Fbar}. The fluctuation $\tl{\bF}=\bF-\av{\bF}$ has zero mean, and the Green--Lagrange strain decomposes exactly as
\begin{equation}
\bE=\tfrac12\big(\av{\bF}^\T\av{\bF}-\I\big)+\sym\big(\av{\bF}^\T\tl{\bF}\big)+\tfrac12\tl{\bF}^\T\tl{\bF} .
\label{eq:Esplit}
\end{equation}
The first term is constant in the element. The second is linear in the fluctuation, and its work on a divergence-free mode reduces to the boundary. The third is a product of interior gradients. The fluctuation is split further into its affine part and a remainder,
\begin{equation}
\tl{\bF}=\mh{\bF}+\ck{\bF},\qquad \mh{\bF}=\Pi_1\bF-\av{\bF},\qquad \ck{\bF}=\bF-\Pi_1\bF,
\label{eq:Fparts}
\end{equation}
where $\Pi_1$ is the $L^2(\Omega_e)$ projection on the tensor fields with affine components. The affine part is linear in $\bX$ with zero mean, and the remainder is orthogonal to all affine fields. The product of the fluctuations becomes
\begin{equation}
\tl{\bF}^\T\tl{\bF}=\mh{\bF}^\T\mh{\bF}+\mh{\bF}^\T\ck{\bF}+\ck{\bF}^\T\mh{\bF}+\ck{\bF}^\T\ck{\bF}.
\label{eq:split}
\end{equation}
The first term is a polynomial, known once the affine part is known, while the other three contain the remainder and depend on the interior of the element. A split of the gradient into a constant and a linear part is also used in finite elements with hourglass stabilisation~\cite{Reese2000} and with enhanced strains~\cite{Korelc1997}, where the linear part is evaluated inside the element.

\subsection{The edge measure}
\label{sec:Estar}
Discarding the whole product of the fluctuations in Eq.~\eqref{eq:Esplit} gives the edge measure
\begin{equation}
\Es=\sym\big(\av{\bF}^\T\bF\big)-\tfrac12\big(\av{\bF}^\T\av{\bF}+\I\big),
\label{eq:Estar}
\end{equation}
so called because the edges determine it without further data. Since the modes are symmetric and $\av{\bF}$ is constant in the element, the work of the first term is $\av{\bF}:\vc{T}_i$ by Eqs.~\eqref{eq:identities} and~\eqref{eq:Fbar}, and the generalised strains are
\begin{equation}
e_i^*=\av{\bF}:\vc{T}_i-\tfrac12\av{\vc{P}}_i:\big(\av{\bF}^\T\av{\bF}+\I\big).
\label{eq:eEstar}
\end{equation}
These strains are quadratic in the nodal positions and exact for any extension of the trace, while the discarded product is of second order in the element size.

\subsection{The affine part of the gradient from the boundary}
\label{sec:moment}
The affine part $\mh{\bF}$ is fixed by the first moments of the gradient. With the centroid $\bX_c$, the size $h_e=\sqrt{A_e}$ and the scaled coordinates $\vc{z}=(\bX-\bX_c)/h_e$, an integration by parts gives them as
\begin{equation}
\int_{\Omega_e}z_I\,\frac{\partial\bx}{\partial X_J}\,\dd\Omega=\int_{\Gamma_e}z_I\,\bx\,n_J\,\dd s-\frac{\delta_{IJ}}{h_e}\,\bar{\bx}_0,\qquad
\bar{\bx}_0=\int_{\Omega_e}\bx\,\dd\Omega,
\label{eq:ibpz}
\end{equation}
with $I,J=1,2$. The boundary integral depends only on the trace. The zeroth moment $\bar{\bx}_0$ does not, and it is taken from the enhanced virtual element spaces of Ahmad et al.~\cite{Ahmad2013}, whose functions have the same integral as their projection
\begin{equation*}
\Pi^\nabla v=\frac1{n_e}\sum_kv(\bX_k)+\Big(\frac1{A_e}\int_{\Gamma_e}v\,\bn\,\dd s\Big)\cdot(\bX-\bX_g).
\end{equation*}
For the hat functions this integral gives
\begin{equation}
\bar{\bx}_0=\sum_km_k\,\bx_k ,\qquad
m_k=\frac{A_e}{n_e}+\vc{g}_k\cdot(\bX_c-\bX_g).
\label{eq:ma}
\end{equation}
The weights depend only on the reference geometry and integrate affine fields exactly. Ahmad et al. introduced these spaces to compute $L^2$ projections in linear problems, and only the weights are taken from them here. The affine part of the fluctuation is then a linear combination of the nodal positions,
\begin{equation}
\begin{gathered}
\mh{\bF}(\bX)=\sum_k\bx_k\otimes\vc{\eta}_k(\bX),\qquad
\vc{\eta}_k=\vc{b}_k^\T\vc{Z}^{-1}\vc{z},\\
\vc{Z}=\int_{\Omega_e}\vc{z}\otimes\vc{z}\,\dd\Omega,\qquad
b_{k,IJ}=\int_{\Gamma_e}N_k\,z_I\,n_J\,\dd s-\delta_{IJ}\frac{m_k}{h_e},
\end{gathered}
\label{eq:Fhat}
\end{equation}
where $\vc{b}_k$ is the $2\times2$ matrix of components $b_{k,IJ}$ and $\vc{Z}$ is computed with Eq.~\eqref{eq:homint}. The fields $\vc{\eta}_k$ are linear with zero mean. Since the weights integrate affine fields exactly, the fields $\vc{\eta}_k$ sum to zero and an affine trace gives $\mh{\bF}=\vc{0}$. For an extension whose zeroth moment is that of Eq.~\eqref{eq:ma}, as for the functions of the enhanced spaces, $\av{\bF}+\mh{\bF}$ is the exact projection $\Pi_1\bF$.

\subsection{The measure \texorpdfstring{$\EG$}{E-Gamma}}
\label{sec:EG}
Adding the product of the affine parts to the edge measure gives the proposed measure
\begin{equation}
\EG=\Es+\tfrac12\,\mh{\bF}^\T\mh{\bF}=\sym\big(\av{\bF}^\T\bF\big)-\tfrac12\big(\av{\bF}^\T\av{\bF}+\I\big)+\tfrac12\,\mh{\bF}^\T\mh{\bF},
\label{eq:EG}
\end{equation}
where the subscript $\Gamma$ indicates that it is computed from the boundary. For an extension whose zeroth moment is that of Eq.~\eqref{eq:ma}, Eqs.~\eqref{eq:Esplit} and~\eqref{eq:split} give its difference from the Green--Lagrange strain,
\begin{equation}
\bE-\EG=\sym\big(\mh{\bF}^\T\ck{\bF}\big)+\tfrac12\,\ck{\bF}^\T\ck{\bF} ,
\label{eq:EGerr}
\end{equation}
which contains only the products with the remainder. The generalised strains are those of the edge measure plus the work of the affine product,
\begin{equation}
e_i=\av{\bF}:\vc{T}_i-\tfrac12\av{\vc{P}}_i:\big(\av{\bF}^\T\av{\bF}+\I\big)+\frac12\int_{\Omega_e}\bS_i:\big(\mh{\bF}^\T\mh{\bF}\big)\,t\,\dd\Omega .
\label{eq:ekEG}
\end{equation}
With Eqs.~\eqref{eq:Fbar} and~\eqref{eq:Fhat} they become a quadratic form of the nodal positions,
\begin{equation}
e_i=\tfrac12\sum_{k,l}(\bx_k\cdot\bx_l)\,M^i_{kl}-\tfrac12\tr\av{\vc{P}}_i,\qquad
M^i_{kl}=C^i_{kl}+C^i_{lk}-D^i_{kl}+\mh{M}^i_{kl},
\label{eq:ekquad}
\end{equation}
with the constant coefficients
\begin{equation}
C^i_{kl}=\frac{\vc{g}_k\cdot\vc{t}_{i,l}}{A_e},\qquad
D^i_{kl}=\frac{\vc{g}_k\cdot\av{\vc{P}}_i\vc{g}_l}{A_e^2},\qquad
\mh{M}^i_{kl}=\int_{\Omega_e}\vc{\eta}_k\cdot\bS_i\,\vc{\eta}_l\;t\,\dd\Omega .
\label{eq:CDM}
\end{equation}
The coefficients $C^i_{kl}$ and $D^i_{kl}$ come from the boundary operators, and $\mh{M}^i_{kl}$ is computed once with Eq.~\eqref{eq:homint}. The edge measure has the same expressions without $\mh{M}^i_{kl}$. With $x_{k,I}$ the $I$-th component of $\bx_k$, the Jacobian and the geometric matrix of the element are
\begin{equation}
B_{i,kI}=\frac{\partial e_i}{\partial x_{k,I}}=\sum_lM^i_{kl}\,x_{l,I},\qquad
G_{kI,lJ}=\sum_i\beta_i\frac{\partial^2e_i}{\partial x_{k,I}\,\partial x_{l,J}}=\delta_{IJ}\sum_i\beta_i\,M^i_{kl} .
\label{eq:BGgl}
\end{equation}
The element thus has the algebraic structure of a total Lagrangian finite element. The Jacobian is linear in the positions, the geometric matrix is constant for given stresses, no rotation is extracted, and the mixed energy of the element is a cubic polynomial in the displacements and the stress parameters.

\subsection{Body forces}
\label{sec:body}
Let a body force $\lambda\bar{\vc{b}}$ per unit reference volume, constant in the element, be added to the first of Eqs.~\eqref{eq:equilibrium}. The stress is then interpolated as the sum of a particular solution and of the divergence-free modes,
\begin{equation}
\bS_h=\lambda\,\bS_p+\sum_{i=1}^{n_\beta}\beta_i\,\bS_i,\qquad \Div\bS_p+\bar{\vc{b}}=\vc{0} ,
\label{eq:Sp}
\end{equation}
where $\bS_p$ is a symmetric polynomial tensor, for instance the diagonal one with components
\begin{equation*}
S_{p,11}=-\bar b_1\,(X_1-X_{g,1}),\qquad S_{p,22}=-\bar b_2\,(X_2-X_{g,2}) .
\end{equation*}
The work of the particular solution on $\EG$ is also computed from the edges. By the divergence theorem and Eq.~\eqref{eq:ma},
\begin{equation}
\int_{\Omega_e}\nabla\bx\,\bS_p\;t\,\dd\Omega=\sum_k\bx_k\otimes\vc{t}_{p,k},\qquad
\vc{t}_{p,k}=\int_{\Gamma_e}N_k\,\bS_p\bn\;t\,\dd s+m_k\,\bar{\vc{b}}\,t ,
\label{eq:tp}
\end{equation}
and the generalised strain $e_p$ of the particular solution is that of Eq.~\eqref{eq:ekquad}, with $\bS_p$ and $\vc{t}_{p,k}$ in place of $\bS_i$ and $\vc{t}_{i,k}$. With its Jacobian $\bB_p=\partial e_p/\partial\bq_e$, Eqs.~\eqref{eq:compat} and~\eqref{eq:equil} become
\begin{equation}
\begin{gathered}
\vc{e}(\bq_e)-\bH_e\bbet_e=\lambda\,\vc{h}_p,\qquad
h_{p,i}=\int_{\Omega_e}\bS_i:\mathbb{C}^{-1}:\bS_p\;t\,\dd\Omega,\\
\sum_e\mathcal{A}_e^\T\big(\bB_e^\T\bbet_e+\lambda\,\bB_p^\T\big)=\lambda\,\vc{p},
\end{gathered}
\label{eq:bodyeqs}
\end{equation}
where the load vector $\vc{p}$ includes the nodal forces $m_k\bar{\vc{b}}\,t$, and the second derivatives of $\lambda\,e_p$ are added to the geometric matrix. In the linear case these forces cancel with those in $\vc{t}_{p,k}$, and the body force enters only through the tractions of $\bS_p$ on the edges.

\subsection{Elements with four and five vertices}
\label{sec:quad}
On elements with four and five vertices the stress modes are affine (Table~\ref{tab:modes}). Let $\Pi^\Gamma_1\bF=\av{\bF}+\mh{\bF}$ be the affine gradient computed from the boundary, which is the projection $\Pi_1\bF$ for the extensions of the enhanced spaces. On these elements $\EG$ gives the same element as the full Green--Lagrange strain of $\Pi^\Gamma_1\bF$, which is the strain of the projected gradient used by displacement-based virtual elements~\cite{Xu2023,XPW2025}. Writing $\bF=\Pi^\Gamma_1\bF+\bF_r$ in Eq.~\eqref{eq:EG} gives
\begin{equation}
\EG-\bE(\Pi^\Gamma_1\bF)=\sym\big(\av{\bF}^\T\bF_r\big).
\label{eq:EGvsPi}
\end{equation}
The work of this difference on an affine mode $\bS_i=\bS^0+\sum_Iz_I\bS^I$ is that of $\av{\bF}\bS_i$ on $\bF_r$, and involves only the mean and the first moments of $\bF_r$. The mean vanishes. By Eqs.~\eqref{eq:ibpz} and~\eqref{eq:ma} the first moments are $-\vc{d}\otimes\vc{e}_I/h_e$, where $\vc{e}_I$ are the unit vectors of the axes and $\vc{d}$ is the difference between the zeroth moment of the extension and $\sum_km_k\bx_k$. The work is then
\begin{equation*}
-\frac{t}{h_e}\,\vc{d}\cdot\av{\bF}\sum_I\bS^I\vc{e}_I=-t\,\vc{d}\cdot\av{\bF}\,\Div\bS_i=0 .
\end{equation*}
The two measures therefore do the same work for any extension, and with $\EG$ the work of $\bE(\Pi^\Gamma_1\bF)$ is computed from edge integrals only. On a parallelogram the bilinear interpolation has an affine gradient and the weights $m_k=A_e/4$ are the integrals of the bilinear functions. The gradient $\Pi^\Gamma_1\bF$ is then the bilinear gradient, and the element coincides with the mixed finite element with bilinear displacements and $2\times2$ Gauss points.

\subsection{Properties of the measure}
\label{sec:properties}
The properties below hold for any polygon, any divergence-free modes and any weights that integrate affine fields exactly.

In the reference configuration the part of $\EG$ that is linear in the displacement is $\sym\nabla\bu$, while $\mh{\bF}$ enters quadratically. The tangent stiffness of the undeformed element is therefore that of the linear element, Eq.~\eqref{eq:Klinear}, and the element has its rank without stabilisation. The Green--Lagrange strain of the mean gradient does not have this property, since its linear part spans only the constant strains. Neither does that of $\Pi_1\bF$ on elements with seven or more vertices, whose linear part spans at most the nine affine strain fields.

If the trace is that of a homogeneous deformation $\bx=\vc{A}\bX+\vc{c}$, then $\av{\bF}=\vc{A}$ and $\mh{\bF}=\vc{0}$. Since the nodal forces $\vc{t}_{i,k}$ of each mode sum to zero, $\vc{T}_i=\vc{A}\av{\vc{P}}_i$, and the generalised strains are the exact work $\av{\vc{P}}_i:\bE(\vc{A})$ of the modes on the strain of the deformation. They vanish for any finite rigid motion. A rigid rotation superposed on any configuration multiplies $\av{\bF}$, $\bF$ and $\mh{\bF}$ on the left, and these quantities enter Eq.~\eqref{eq:EG} only through products of the form $(\cdot)^\T(\cdot)$. The measure is therefore objective, and finite homogeneous deformations are reproduced exactly on any mesh.

For a smooth deformation with the exact trace and the exact zeroth moment, the affine part of the fluctuation is of first order in the element size and the remainder of second order. By Eq.~\eqref{eq:EGerr} the error per unit area is then of third order. On the constant modes the product of the affine part with the remainder does no work, by the orthogonality of the projection, and the error is of fourth order. The edge measure is of second order. These orders are a consistency property of the measure. The element uses the linear trace and the weights $m_k$, whose errors are common to every measure built on them.

\subsection{Biot measure in the polar frame of the mean gradient}
\label{sec:biot}
A corotational formulation describes the element in a frame that follows its mean rotation~\cite{CrisfieldMoita1996,Battini2008}. In the same discretisation this frame is given by the polar decomposition $\av{\bF}=\av{\vc{R}}\,\av{\vc{U}}$ of the mean gradient, which exists for $\det\av{\bF}>0$. The rotation $\av{\vc{R}}=\vc{R}(\theta)$ is exact for any finite rotation, with
\begin{equation}
\theta=\operatorname{atan2}(f_s,f_c),\qquad
f_s=\av F_{21}-\av F_{12},\qquad
f_c=\av F_{11}+\av F_{22} .
\label{eq:theta}
\end{equation}
In the rotated frame the strain is linear in $\bF$,
\begin{equation}
\vc{\varepsilon}=\sym\big(\av{\vc{R}}^\T\bF\big)-\I,\qquad
e_i=\av{\vc{R}}:\vc{T}_i-\tr\av{\vc{P}}_i ,
\label{eq:eBiot}
\end{equation}
and its mean is the Biot strain $\av{\vc{U}}-\I$ of the mean gradient. This is the frame of zero spin at the centroid of Crisfield and Moita~\cite{CrisfieldMoita1996}, used by Yaw~\cite{Yaw2024IJNME} for a corotational virtual element. The law of Eq.~\eqref{eq:constitutive} relates $\vc{\varepsilon}$ to the stress parameters, which are then conjugate to $\vc{\varepsilon}$, and the Jacobian and the geometric matrix have the components
\begin{equation}
\begin{aligned}
B_{i,kI}&=\big(\av{\vc{R}}\,\vc{t}_{i,k}\big)_I+(\av{\vc{R}}':\vc{T}_i)\,\theta_{,kI},\\
G_{kI,lJ}&=\sum_i\beta_i\Big[v^i_{kI}\,\theta_{,lJ}+\theta_{,kI}\,v^i_{lJ}-(\av{\vc{R}}:\vc{T}_i)\,\theta_{,kI}\,\theta_{,lJ}+(\av{\vc{R}}':\vc{T}_i)\,\theta_{,kI\,lJ}\Big],
\end{aligned}
\label{eq:BGbiot}
\end{equation}
where the comma denotes the derivative with respect to the nodal positions, $\av{\vc{R}}'=\dd\av{\vc{R}}/\dd\theta$ and $v^i_{kI}=(\av{\vc{R}}'\vc{t}_{i,k})_I$. The derivatives of the angle are
\begin{equation}
\begin{aligned}
\theta_{,kI}&=\frac{f_c\,f_{s,kI}-f_s\,f_{c,kI}}{f_s^2+f_c^2},\\
\theta_{,kI\,lJ}&=\frac{(f_s^2-f_c^2)(f_{s,kI}f_{c,lJ}+f_{c,kI}f_{s,lJ})-2f_sf_c\,(f_{s,kI}f_{s,lJ}-f_{c,kI}f_{c,lJ})}{(f_s^2+f_c^2)^2},
\end{aligned}
\label{eq:dtheta}
\end{equation}
with constant derivatives of $f_s$ and $f_c$, which are linear in the nodal positions.

The measure is linearly consistent, objective and exact for homogeneous deformations. Its rotation is constant in the element, so that its error with respect to the Biot strain is of first order in the element size times the strain, and of second order on the constant modes. Its strains and its energy are not polynomials in the displacements.

\section{Solution of the discrete equations}
\label{sec:solution}

This section describes the path-following solution of the discrete equations in the displacements and the stress parameters, the static condensation of the latter and the buckling analysis along a linear fundamental path.

\subsection{Path following}
\label{sec:riks}
The unknowns are the nodal displacements $\bq$ and the stress parameters of all the elements, collected in the vector $\bbet$. With the generalised strains $\vc{e}$ collected in the same order, the global Jacobian $\bB=\partial\vc{e}/\partial\bq$ and the block-diagonal flexibility $\bH$, Eqs.~\eqref{eq:equil} and~\eqref{eq:compat} read
\begin{equation}
\begin{aligned}
\bB(\bq)^\T\bbet-\lambda\,\vc{p}&=\vc{0},\\
\vc{e}(\bq)-\bH\bbet&=\vc{0}.
\end{aligned}
\label{eq:mixed}
\end{equation}
With $\EG$ the generalised strains are quadratic and the Jacobian linear in the displacements, so that both equations are quadratic polynomials in the unknowns. For varying $\lambda$ their solutions form the equilibrium path, which may contain limit points and bifurcations.

The path is traced with the arc-length method of Riks~\cite{Riks}. Each step starts from the last converged point with a predictor, and a corrector returns to the path through the Newton iterations
\begin{equation}
\begin{pmatrix}\bG(\bbet)&\bB^\T\\ \bB&-\bH\end{pmatrix}
\begin{pmatrix}\delta\bq\\ \delta\bbet\end{pmatrix}
-\delta\lambda\begin{pmatrix}\vc{p}\\ \vc{0}\end{pmatrix}
=\begin{pmatrix}\lambda\,\vc{p}-\bB^\T\bbet\\ \bH\bbet-\vc{e}\end{pmatrix},
\label{eq:newton}
\end{equation}
where $\bG$ is assembled from the geometric matrices $\bG_e$ of the elements. The system is completed by the arc-length constraint, which fixes the correction of the load multiplier. Configuration-dependent conservative loads add their load stiffness to the first block of the matrix. Values at a prescribed load are obtained from the last point of the path below it by Newton iterations at fixed load, with $\delta\lambda=0$.

\subsection{Static condensation}
\label{sec:condensation}
The stress parameters of an element are not shared with the others and are eliminated by static condensation. The second row of Eq.~\eqref{eq:newton} gives in each element
\begin{equation}
\delta\bbet_e=\bH_e^{-1}\big(\vc{e}(\bq_e)+\bB_e\,\delta\bq_e\big)-\bbet_e ,
\label{eq:dbeta}
\end{equation}
and its substitution in the first row leaves a system in the nodal displacements only,
\begin{equation}
\begin{gathered}
\vc{K}_t\,\delta\bq-\vc{p}\,\delta\lambda=\lambda\,\vc{p}-\sum_e\mathcal{A}_e^\T\bB_e^\T\bH_e^{-1}\vc{e}(\bq_e),\\
\vc{K}_t=\sum_e\mathcal{A}_e^\T\big(\bB_e^\T\bH_e^{-1}\bB_e+\bG_e(\bbet_e)\big)\mathcal{A}_e .
\end{gathered}
\label{eq:Kt}
\end{equation}
After each correction the stress parameters are updated with Eq.~\eqref{eq:dbeta}. The global system has the size and the sparsity of that of a displacement-based element with the same nodes.

\subsection{Element computations from the boundary}
\label{sec:computations}
Once per element, in the reference configuration, the local frame, the boundary operators $\vc{g}_k$, $\vc{t}_{i,k}$ and $\vc{b}_k$, the weights $m_k$, the flexibility $\bH_e$ and the coefficients $M^i_{kl}$ are computed from the edges. At each iteration the generalised strains, the Jacobian and the geometric matrix follow from Eqs.~\eqref{eq:ekquad} and~\eqref{eq:BGgl} as products of these coefficients with the nodal positions.

\subsection{Cubic energy and buckling along the fundamental path}
\label{sec:cubic}
With $\EG$ the generalised strains are quadratic in the displacements,
\begin{equation}
\vc{e}(\bq_e)=\mh{\bB}_e\bq_e+\tfrac12\,\bq_e^\T\vc{\mathcal{M}}\,\bq_e,\qquad
\bB_e(\bq_e)=\mh{\bB}_e+\bB_{1,e}(\bq_e),
\end{equation}
where $\vc{\mathcal{M}}$ has the components $\mathcal{M}_{i,kI,lJ}=\delta_{IJ}M^i_{kl}$ of Eq.~\eqref{eq:ekquad} and $\bB_{1,e}$ is linear in $\bq_e$. The mixed functional of Eq.~\eqref{eq:HRe} is a cubic polynomial in $(\bq,\bbet)$. Let $(\mh{\bq},\mh{\bbet})$ be the linear solution for $\lambda=1$. Along the linear fundamental path $\lambda(\mh{\bq},\mh{\bbet})$ the second variation of the functional is exactly linear in $\lambda$, and the critical states solve the linear eigenvalue problem
\begin{equation}
\left(\begin{pmatrix}\vc{0}&\mh{\bB}^\T\\ \mh{\bB}&-\bH\end{pmatrix}
+\lambda\begin{pmatrix}\bG(\mh{\bbet})&\bB_1(\mh{\bq})^\T\\ \bB_1(\mh{\bq})&\vc{0}\end{pmatrix}\right)
\begin{pmatrix}\dot{\bq}\\ \dot{\bbet}\end{pmatrix}=\vc{0},
\label{eq:mixedbuckling}
\end{equation}
assembled over the elements. No term of the energy is neglected, and the only approximation lies in the assumed path, which is not an equilibrium path. Condensing $\dot{\bbet}_e$ element by element gives the quadratic eigenvalue problem
\begin{equation}
\begin{gathered}
\big(\vc{K}_0+\lambda\vc{K}_1+\lambda^2\vc{K}_2\big)\dot{\bq}=\vc{0},\\
\vc{K}_1=\textstyle\sum_e\mathcal{A}_e^\T\big(\bG_e(\mh{\bbet}_e)+\mh{\bB}_e^\T\bH_e^{-1}\bB_{1,e}+\bB_{1,e}^\T\bH_e^{-1}\mh{\bB}_e\big)\mathcal{A}_e,\\
\vc{K}_2=\textstyle\sum_e\mathcal{A}_e^\T\bB_{1,e}^\T\bH_e^{-1}\bB_{1,e}\mathcal{A}_e,
\end{gathered}
\label{eq:qep}
\end{equation}
with $\bB_{1,e}=\bB_{1,e}(\mh{\bq}_e)$ and $\vc{K}_0$ the linear stiffness. It has the same eigenvalues as Eq.~\eqref{eq:mixedbuckling}. Neglecting the pre-buckling displacements, that is $\bB_{1,e}$, gives the classical linearised problem
\begin{equation*}
\big(\vc{K}_0+\lambda\vc{K}_g\big)\dot{\bq}=\vc{0},\qquad \vc{K}_g=\textstyle\sum_e\mathcal{A}_e^\T\bG_e(\mh{\bbet}_e)\mathcal{A}_e .
\end{equation*}
With the Biot measure the energy is not polynomial, and only the linearised problem is used.

\section{Numerical tests}
\label{sec:tests}

This section assesses the element with the measure $\EG$. The Biot measure of Section~\ref{sec:biot}, which has the kinematics of a corotational element, is used for comparison within the same discretisation. The edge measure $\Es$ is used in the order test and, on Cook's membrane and on the cantilever strip, to show the effect of the product of the affine parts. On these two tests the plane stress elements CPS4, CPS4I and CPS8 of Abaqus~\cite{Abaqus2020} are also used, with the constitutive law of Eq.~\eqref{eq:constitutive}. The tests and their aims are the following.
\begin{itemize}
\item The patch test checks homogeneous deformations with finite stretches and rotations on distorted quadrilaterals and polygons.
\item The test on single elements measures the order of the error of $\EG$, $\Es$ and Biot in the element size.
\item Cook's membrane compares quadrilateral and polygonal meshes on a panel where bending, shear and stretching act together.
\item The cantilever strip under end loads studies the accuracy of coarse meshes along the equilibrium paths, the convergence of displacements, energy and critical loads, and the sensitivity to mesh distortion.
\item The roll-up of a more slender strip involves rotations up to $2\pi$.
\item The shallow arch has a snap-through with two limit points, which is compared with buckling analyses along the linear fundamental path.
\item The tapered perforated cantilevers compare polygonal meshes obtained by cutting a regular grid with the holes and quadrilateral meshes of the same size.
\end{itemize}

Lengths are in mm, forces in N and stresses in MPa. No body force is applied. A quadrilateral mesh $n_x\times n_y$ has $n_x$ elements along the axis of the structure and $n_y$ through its depth, and its elements are rectangles unless otherwise stated. Except in the last test, the polygonal meshes are duals of Delaunay triangulations. The points of the triangulation form a structured grid of $n_x\times n_y$ cells on each block of the domain, and the interior points are moved at random by up to $\pm j/2$ grid spacings, with $j=0.25$ unless otherwise stated. Each point generates a polygon whose vertices are the centroids of the adjacent triangles, and a boundary point adds itself and the midpoints of its two boundary edges, so that a grid of $n_x\times n_y$ cells gives $(n_x+1)(n_y+1)$ elements. In each test the dual meshes are denoted m1, m2 and so on in order of refinement. Their elements have four to eight vertices, the boundary is reproduced exactly with collinear nodes, and every element of every mesh has rank $2n_e-3$.

In the convergence figures the abscissa is $-\log_{10}\sqrt{\mathrm{dof}}$, with dof the number of degrees of freedom, and the ordinate is $\log_{10}$ of the relative error $\mathcal{E}$, so that a slope $k$ is an order $k$ in the element size. The errors are measured on displacements and on the complementary energy
\begin{equation}
\Phi_c=\frac12\sum_e\bbet_e^\T\bH_e\bbet_e .
\label{eq:Phic}
\end{equation}
 The Green--Lagrange and Biot measures imply different constitutive laws, and their solutions converge to slightly different limits. Each measure is therefore compared with a reference computed with its own law, on a $640\times64$ mesh of rectangles unless otherwise stated. In the tables the element is HVE for the hybrid virtual element, on quadrilaterals and polygons alike, and has the name of the library for those of Abaqus. The stress maps show the hybrid stresses sampled inside each element, which are discontinuous between elements.

\FloatBarrier
\subsection{Patch test}
\label{sec:patch}
\begin{figure}[!htbp]
\centering
\includegraphics{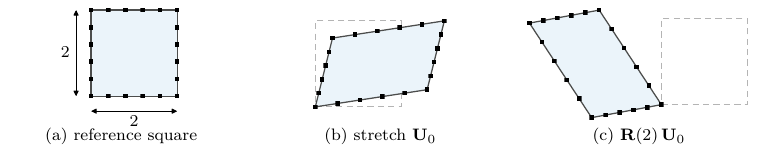}
\caption{Patch test: (a) square with prescribed boundary nodes; (b), (c) imposed finite states.}
\label{fig:patchgeo}
\end{figure}

\begin{figure}[!htbp]
\centering
\includegraphics{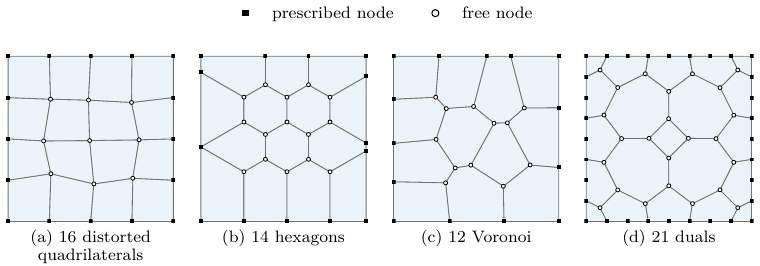}
\caption{Patch test: meshes.}
\label{fig:patchmeshes}
\end{figure}

A square of side 2, with $E=1$, $\nu=0.3$ and $t=0.1$, is given at its boundary nodes the positions of a homogeneous deformation $\bx=\vc{F}_0\bX$, with the interior nodes free (Fig.~\ref{fig:patchgeo}). Three states are imposed: a small deformation with $\vc{F}_0-\I$ of order $10^{-3}$, a finite stretch $\vc{U}_0$ with principal stretches $1.37$ and $0.73$, and the same stretch followed by a rotation of 2\,rad. The four meshes of Fig.~\ref{fig:patchmeshes} are used.

Table~\ref{tab:patch} gives the largest error of the interior positions, relative to the largest displacement. All the entries are at round-off, including those of the rotation of 2\,rad. The small state has the largest entries, because the same round-off is divided by a displacement of order $10^{-3}$. The stresses equal $\mathbb{C}:\bE(\vc{F}_0)$ for $\EG$ and $\mathbb{C}:(\vc{U}_0-\I)$ for Biot to within $3\times10^{-11}$.

\begin{table}[!htbp]
\centering
\caption{Patch test: largest relative error of the interior positions.}
\label{tab:patch}
\footnotesize\setlength{\tabcolsep}{2.4pt}
\begin{tabular}{lcccccc}
\toprule
 & \multicolumn{3}{c}{$\mathbf{E}_\Gamma$} & \multicolumn{3}{c}{Biot}\\
\cmidrule(lr){2-4}\cmidrule(lr){5-7}
patch & small & stretch & $+$ rotation & small & stretch & $+$ rotation\\
\midrule
distorted quadrilaterals & $6.5\times10^{-14}$ & $7.0\times10^{-16}$ & $1.8\times10^{-16}$ & $1.7\times10^{-13}$ & $3.4\times10^{-16}$ & $8.9\times10^{-17}$\\
hexagons & $7.7\times10^{-14}$ & $1.5\times10^{-15}$ & $3.0\times10^{-16}$ & $1.8\times10^{-13}$ & $7.5\times10^{-16}$ & $1.4\times10^{-16}$\\
Voronoi & $6.5\times10^{-14}$ & $1.9\times10^{-15}$ & $3.3\times10^{-16}$ & $3.5\times10^{-13}$ & $7.0\times10^{-16}$ & $1.4\times10^{-16}$\\
duals & $5.9\times10^{-14}$ & $3.4\times10^{-15}$ & $7.1\times10^{-16}$ & $1.4\times10^{-13}$ & $5.7\times10^{-16}$ & $2.0\times10^{-16}$\\
\bottomrule
\end{tabular}
\end{table}

\FloatBarrier
\subsection{Order of the measure on single elements}
\label{sec:order}
\begin{figure}[!htbp]
\centering
\includegraphics{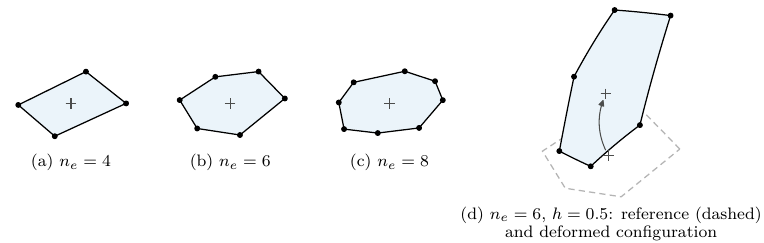}
\caption{Order of the measure: (a)--(c) distorted elements at $h=0.5$ around $\bX_0$ (cross); (d) the element of (b) mapped by the smooth deformation of Eq.~\eqref{eq:smooth}.}
\label{fig:ordergeo}
\end{figure}

This test separates the accuracy of the measure from that of the discretisation. A single element of size $h$, placed around the point $\bX_0=(0.6,-0.4)$, is subjected to the smooth deformation
\begin{equation}
\bx(\bX)=\vc{R}(0.7)\,\big(\bX+\vc{w}(\bX)\big),\qquad \vc{w}=\begin{pmatrix}0.3\sin X_2+0.2X_1^2\\ 0.4\sin X_1+0.25X_1X_2\end{pmatrix},
\label{eq:smooth}
\end{equation}
whose strains are of order $0.3$ (Fig.~\ref{fig:ordergeo}). The generalised strains of the modes are computed with $\EG$, $\Es$ and Biot from the exact boundary values and the exact zeroth moment of the position. They are compared with the exact work of the modes on the Green--Lagrange strain of the deformation, or on its Biot strain for the Biot measure. For each mode the difference is divided by the element area, the largest value of the mode and the largest strain, and the error is the largest of these values over the modes. The element size decreases from $0.5$ to $0.0156$.

\begin{figure}[!htbp]
\centering
\includegraphics{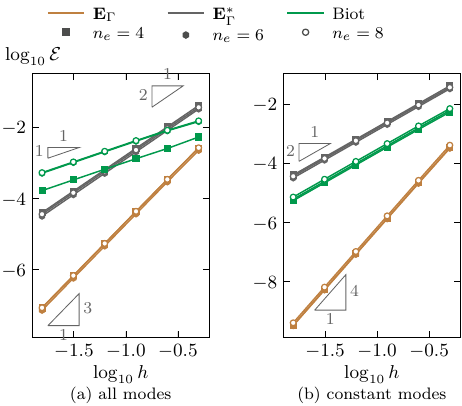}
\caption{Order of the measure: error of the work of (a) all the modes and (b) the constant modes against the element size, with the exact trace and zeroth moment.}
\label{fig:order}
\end{figure}

In Fig.~\ref{fig:order} the lines of $\EG$ for the three elements are superposed, with slope three on all the modes and four on the constant ones, the orders of Section~\ref{sec:properties}. The edge measure has slope two in both panels, since the product that it discards is of second order on every mode. The Biot measure has slope one on all the modes and two on the constant ones, with a level that changes with the shape of the element. On all the modes its distance from $\EG$ therefore grows as the element becomes smaller. With the data of the element, that is the linear trace and the weights of Eq.~\eqref{eq:ma}, the error of the three measures is that of the interpolation of the trace, of second order on a regular quadrilateral and of first order on the other elements tested. The accuracy of the element is therefore assessed by the convergence of the solutions in the following tests.

\FloatBarrier
\subsection{Cook's membrane}
\label{sec:cook}
\begin{figure}[!htbp]
\centering
\includegraphics{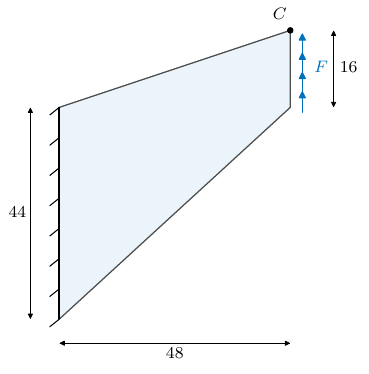}
\caption{Cook's membrane: geometry, constraint and load.}
\label{fig:cookgeo}
\end{figure}

Cook's membrane is a tapered panel, often used in finite elasticity~\cite{vanHuyssteen2020}, with vertices $(0,0)$, $(48,44)$, $(48,60)$ and $(0,44)$, with $t=1$, $E=1$ and $\nu=1/3$. It is clamped at $X=0$ and loaded on the edge $X=48$ by a uniform shear traction with resultant $F=\lambda F_0$, $F_0=0.5$ (Fig.~\ref{fig:cookgeo}). The vertical displacement $v_C$ of the corner $C=(48,60)$ is monitored.

\begin{figure}[!htbp]
\centering
\includegraphics{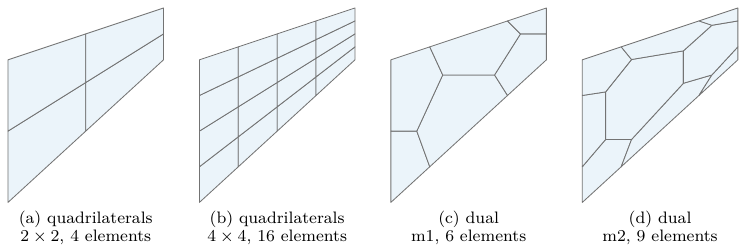}
\caption{Cook's membrane: two coarsest meshes of each family.}
\label{fig:cookmeshes}
\end{figure}

The quadrilateral meshes are $N\times N$ grids mapped onto the panel, with elements that are not parallelograms. The dual mesh m1 is generated by a $2\times1$ grid, and m2 to m5 by the $N\times N$ grids with $N=2$, 4, 8 and 16 (Fig.~\ref{fig:cookmeshes}). The reference of each law is the solution on $128\times128$ quadrilaterals.

\begin{figure}[!htbp]
\centering
\includegraphics{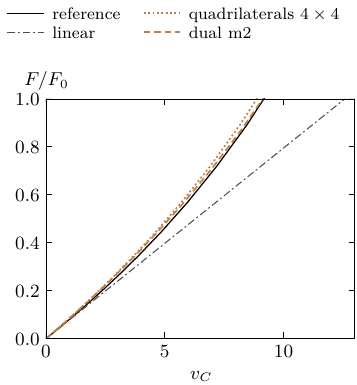}
\caption{Cook's membrane: load against vertical displacement of the corner $C$.}
\label{fig:cookpaths}
\end{figure}

Figure~\ref{fig:cookpaths} shows the paths of the $4\times4$ quadrilaterals and of the dual m2 with $\EG$, together with the reference path and the linear solution. The panel stiffens as it rotates. Both coarse meshes are stiffer than the reference in the first steps. As the load grows the dual approaches the reference and nearly reaches it at $\lambda=1$, while the quadrilaterals remain stiffer.

Table~\ref{tab:cook} gives $v_C$ at $\lambda=1$ on the coarse meshes. The two laws converge to different displacements, because they are two different materials as soon as the strains are finite. The Green--Lagrange strain of a fibre exceeds its Biot strain by half the square of the elongation, and with the same elastic constants the stress is different. In this test the strains are of the order of one tenth, and the difference is visible on every mesh. Each measure is compared with the reference of its own law, and the errors are not affected.

\begin{table}[!htbp]
\centering
\caption{Cook's membrane: vertical displacement $v_C$ of the corner at $\lambda=1$ and its error against the reference of each law.}
\label{tab:cook}
\footnotesize\setlength{\tabcolsep}{5pt}
\begin{tabular}{llrrrrrr}
\toprule
 & & & & \multicolumn{2}{c}{$\mathbf{E}_\Gamma$} & \multicolumn{2}{c}{Biot}\\
\cmidrule(lr){5-6}\cmidrule(lr){7-8}
mesh & element & elements & dof & $v_C$ & error [\%] & $v_C$ & error [\%]\\
\midrule
quadrilaterals $2\times2$ & HVE & 4 & 18 & 8.582 & $-6.61$ & 8.529 & $-9.27$\\
quadrilaterals $4\times4$ & HVE & 16 & 50 & 8.891 & $-3.24$ & 9.041 & $-3.82$\\
quadrilaterals $8\times8$ & HVE & 64 & 162 & 9.073 & $-1.26$ & 9.268 & $-1.40$\\
quadrilaterals $16\times16$ & HVE & 256 & 578 & 9.144 & $-0.48$ & 9.352 & $-0.51$\\
\midrule
dual m1 & HVE & 6 & 32 & 9.195 & $0.07$ & 9.339 & $-0.65$\\
dual m2 & HVE & 9 & 48 & 9.136 & $-0.57$ & 9.208 & $-2.04$\\
dual m3 & HVE & 25 & 128 & 9.156 & $-0.36$ & 9.328 & $-0.77$\\
dual m4 & HVE & 81 & 384 & 9.166 & $-0.25$ & 9.361 & $-0.42$\\
dual m5 & HVE & 289 & 1280 & 9.177 & $-0.13$ & 9.383 & $-0.18$\\
\midrule
quadrilaterals $4\times4$ & CPS4 & 16 & 50 & 7.693 & $-16.28$ & & \\
quadrilaterals $4\times4$ & CPS4I & 16 & 50 & 8.776 & $-4.49$ & & \\
quadrilaterals $2\times2$ & CPS8 & 4 & 42 & 8.675 & $-5.59$ & & \\
quadrilaterals $4\times4$ & CPS8 & 16 & 130 & 9.054 & $-1.47$ & & \\
\midrule
quadrilaterals $128\times128$ & HVE & 16384 & 33282 & 9.189 & & 9.400 &\\
\bottomrule
\end{tabular}
\end{table}

On the quadrilaterals the two measures have close errors from the $4\times4$ mesh on. The duals are more accurate for the same number of dof, and with $\EG$ the nine elements of m2 are about as accurate as the $16\times16$ quadrilaterals. The two measures differ most on the coarsest duals, where the rotation varies most within an element and the error of Biot is a few times that of $\EG$. The errors of the coarsest duals are not monotonic, and that of m1 is smaller than those of the finer meshes.

Among the Abaqus elements, CPS4 locks in bending and CPS4I is less accurate than the HVE on the same quadrilaterals. CPS8 is less accurate than the duals with a similar number of dof.

The errors of the edge measure $\Es$ are close to those of Biot on both families of meshes. The higher accuracy of $\EG$ on coarse meshes therefore comes from the product of the affine parts, which is the only difference between $\EG$ and $\Es$.

\begin{figure}[!htbp]
\centering
\includegraphics{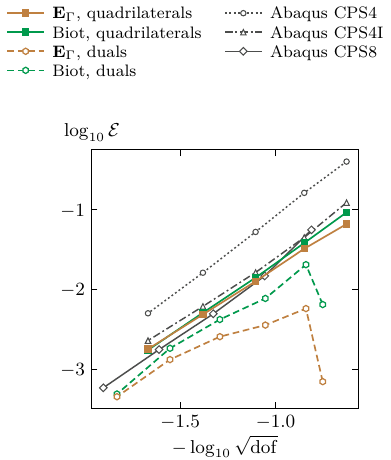}
\caption{Cook's membrane: convergence of $v_C$ at $\lambda=1$.}
\label{fig:cookconv}
\end{figure}

Figure~\ref{fig:cookconv} extends the comparison to meshes with up to $32\times32$ cells, with the Abaqus elements on the same grids as the quadrilaterals. The two curves of the quadrilaterals are superposed from the $4\times4$ mesh on. All the slopes are limited by the stress singularity at the corners of the clamped edge, and the higher order of CPS8 gives little advantage on fine meshes. For a given number of dof the duals with $\EG$ have the smallest error of all the elements.

\FloatBarrier
\subsection{Cantilever strip under end loads}
\label{sec:cantilever}
\begin{figure}[!htbp]
\centering
\includegraphics{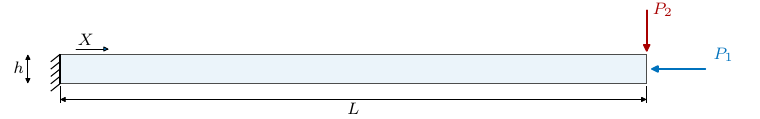}
\caption{Cantilever strip: geometry, constraint and end forces.}
\label{fig:cantgeo}
\end{figure}

\begin{figure}[!htbp]
\centering
\includegraphics{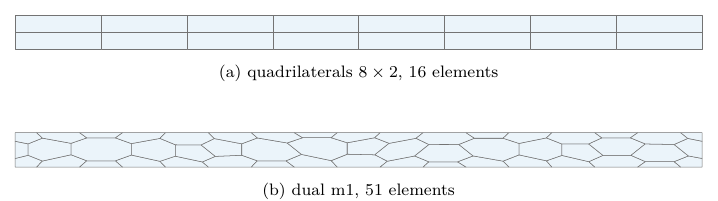}
\caption{Cantilever strip: coarsest meshes.}
\label{fig:cantmeshes}
\end{figure}

A strip of length $L=100$, depth $h=5$ and thickness $t=1$, with $E=12000$ and $\nu=0$, is clamped at $X=0$ (Fig.~\ref{fig:cantgeo}). An axial force $P_1$ and a transverse force $P_2$ act at the free end, distributed on the end section by tributary lengths. In the first load case the compressive force $P_1$ acts together with the imperfection $P_2=10^{-3}P_1$ and is measured by the multiplier $\lambda=P_1/P_{cr}$ of the Euler load
\begin{equation*}
P_{cr}=\frac{\pi^2EI}{4L^2},\qquad I=\frac{th^3}{12} .
\end{equation*}
In the second, the dead load $P_2=\lambda EI/L^2$ acts alone, with $0\le\lambda\le10$. The dual meshes m1, m2, m3 and m4 are generated by the $16\times2$, $32\times2$, $64\times4$ and $128\times8$ grids. Figure~\ref{fig:cantmeshes} shows the coarsest mesh of each family.

The classical reference for both load cases is the inextensible elastica, given in terms of elliptic integrals by Mattiasson~\cite{Mattiasson1981} for the transverse load and by
\begin{equation*}
\frac{P_1}{P_{cr}}=\Big(\frac{2K(k)}{\pi}\Big)^2,\qquad k=\sin\frac{\alpha}{2},
\end{equation*}
for the axial load, with $\alpha$ the tip rotation and $K$ the complete elliptic integral of the first kind. The elastica neglects the axial and shear flexibility, which is small but not negligible with respect to the errors of the finer meshes. It is therefore shown in the figures, while the errors along the paths are measured against the path of $320\times16$ rectangles with the same law.

Table~\ref{tab:euler} gives the critical multiplier of the linearised problem and the largest error on $P_1$ along the path at equal tip rotation, up to rotations of $165^\circ$. On rectangles the two measures have the same linear stiffness and nearly equal critical multipliers. They separate in the post-buckling range, where the Biot measure takes a single rotation for each element from its mean gradient, and on the coarse meshes its error is about twice that of $\EG$. On the duals the two measures have the same error, which is that of the critical multiplier. It comes from the linear bending stiffness of the coarse polygons and decreases with the mesh.

\begin{table}[!htbp]
\centering
\caption{Cantilever strip, load $P_1$: critical multiplier of each measure and largest error on $P_1$ along the path.}
\label{tab:euler}
\footnotesize\setlength{\tabcolsep}{5pt}
\begin{tabular}{lrrcccc}
\toprule
 & & & \multicolumn{2}{c}{$\mathbf{E}_\Gamma$} & \multicolumn{2}{c}{Biot}\\
\cmidrule(lr){4-5}\cmidrule(lr){6-7}
mesh & elements & dof & $\lambda_{cr}$ & error [\%] & $\lambda_{cr}$ & error [\%]\\
\midrule
quadrilaterals $8\times2$ & 16 & 54 & 1.0049 & 5.67 & 1.0054 & 11.74\\
quadrilaterals $12\times2$ & 24 & 78 & 1.0013 & 2.03 & 1.0018 & 4.50\\
quadrilaterals $16\times2$ & 32 & 102 & 1.0001 & 1.10 & 1.0006 & 2.36\\
quadrilaterals $40\times2$ & 80 & 246 & 0.9987 & 0.32 & 0.9992 & 0.51\\
dual m1 & 51 & 272 & 1.0204 & 2.20 & 1.0211 & 2.25\\
dual m2 & 99 & 528 & 1.0089 & 1.06 & 1.0094 & 1.12\\
dual m3 & 325 & 1568 & 1.0011 & 0.28 & 1.0016 & 0.28\\
\bottomrule
\end{tabular}
\end{table}

\begin{figure}[!htbp]
\centering
\includegraphics{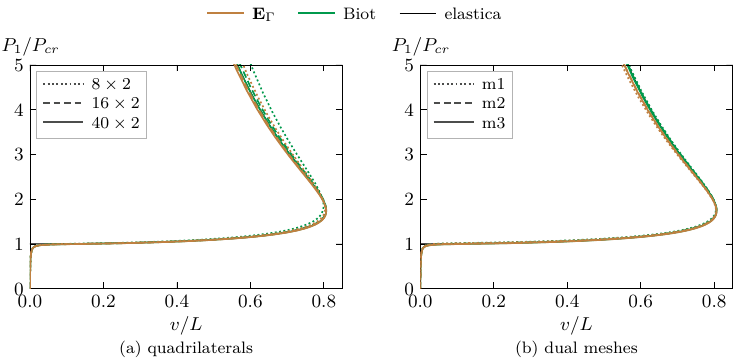}
\caption{Cantilever strip, load $P_1$: load against lateral tip displacement.}
\label{fig:eulerpaths}
\end{figure}

In Fig.~\ref{fig:eulerpaths} the $8\times2$ rectangles with Biot leave the elastica in the descending part of the curve, where the rotations are largest. The other curves are close to the elastica on both families of meshes.

\begin{figure}[!htbp]
\centering
\includegraphics{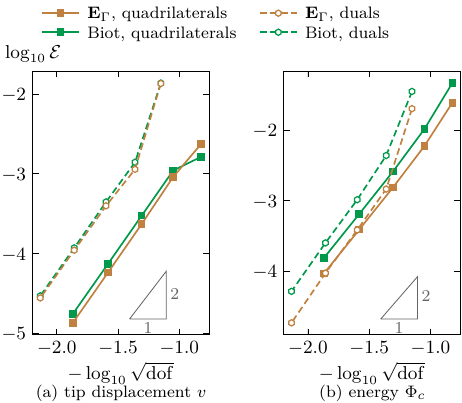}
\caption{Cantilever strip, load $P_1=2P_{cr}$: convergence.}
\label{fig:eulerconv}
\end{figure}

Figure~\ref{fig:eulerconv} shows the convergence at $P_1=2P_{cr}$ of the lateral tip displacement and of the complementary energy of Eq.~\eqref{eq:Phic}, on rectangles from $10\times1$ to $160\times16$ and on five duals, each generated by halving the cells of the previous grid. Both quantities converge with order two. The difference between the two measures is seen on the energy, where the curve of $\EG$ is below that of Biot on both families. The displacement is close to its maximum along the path (Fig.~\ref{fig:eulerpaths}) and is little sensitive to an error on the load, so that the two measures give almost the same curves.

The critical loads of the first load case are also computed along the linear fundamental path, without imperfection, with the quadratic problem of Eq.~\eqref{eq:qep} for $\EG$ and the linearised problem for Biot. Four families of meshes are refined. They are rectangles from $20\times2$, the same grids with interior nodes moved at random by up to $0.3$ times the depth of an element, duals of unperturbed grids from $32\times2$, and duals with $j=0.25$. The reference multipliers of each law are extrapolated from $320\times32$ and $640\times64$ rectangles. They are below the Euler--Bernoulli values $(2n-1)^2$, the more so for the higher modes, because of the shear and axial flexibility of the membrane.

\begin{figure}[!htbp]
\centering
\includegraphics{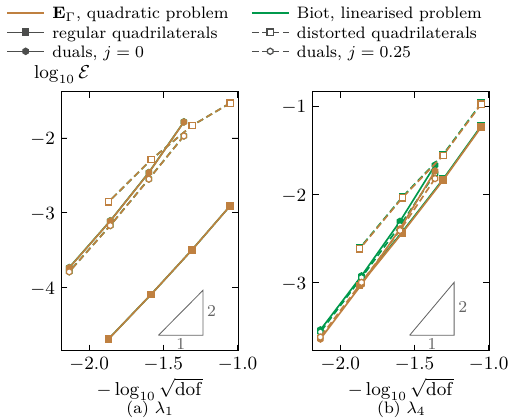}
\caption{Cantilever strip, load $P_1$: convergence of the first and fourth critical multipliers along the linear fundamental path.}
\label{fig:buckconv}
\end{figure}

Figure~\ref{fig:buckconv} shows the error of the first and fourth multipliers. All the families converge, with order two on the regular meshes, and the two measures give practically the same curves. The critical load is governed by the linear stiffness of the element, which the two measures share. On $\lambda_1$ the rectangles are more accurate than the other meshes, while on $\lambda_4$, whose mode has shorter waves, the duals are about as accurate as the rectangles.

Under the transverse load Table~\ref{tab:mattiasson} gives the largest error on the tip deflection $w$ and on the axial tip displacement $u$ along the path. The results confirm those of the axial load. On coarse rectangles the error of Biot is almost twice that of $\EG$, and on the duals the two measures agree and share the error of the linear bending stiffness, which is halved from m1 to m2.

\begin{table}[!htbp]
\centering
\caption{Cantilever strip, load $P_2$: largest error [\%] on $w$ and $u$ for $0.5\le\lambda\le10$.}
\label{tab:mattiasson}
\footnotesize\setlength{\tabcolsep}{5pt}
\begin{tabular}{llrrcccc}
\toprule
 & & & & \multicolumn{2}{c}{$\mathbf{E}_\Gamma$} & \multicolumn{2}{c}{Biot}\\
\cmidrule(lr){5-6}\cmidrule(lr){7-8}
mesh & element & elements & dof & $w$ & $u$ & $w$ & $u$\\
\midrule
quadrilaterals $8\times2$ & HVE & 16 & 54 & 1.10 & 2.15 & 2.02 & 3.84\\
quadrilaterals $16\times2$ & HVE & 32 & 102 & 0.18 & 0.37 & 0.31 & 0.65\\
quadrilaterals $40\times2$ & HVE & 80 & 246 & 0.054 & 0.094 & 0.072 & 0.13\\
dual m1 & HVE & 51 & 272 & 2.14 & 4.14 & 2.16 & 4.21\\
dual m2 & HVE & 99 & 528 & 1.00 & 1.98 & 1.00 & 2.00\\
dual m3 & HVE & 325 & 1568 & 0.26 & 0.53 & 0.26 & 0.53\\
\midrule
quadrilaterals $8\times2$ & CPS4I & 16 & 54 & 2.06 & 3.89 & & \\
quadrilaterals $16\times2$ & CPS4I & 32 & 102 & 0.32 & 0.66 & & \\
quadrilaterals $40\times2$ & CPS4I & 80 & 246 & 0.072 & 0.13 & & \\
quadrilaterals $8\times1$ & CPS8 & 8 & 86 & 0.70 & 1.32 & & \\
quadrilaterals $16\times1$ & CPS8 & 16 & 166 & 0.086 & 0.14 & & \\
quadrilaterals $40\times1$ & CPS8 & 40 & 406 & 0.036 & 0.051 & & \\
\bottomrule
\end{tabular}
\end{table}

The errors of the edge measure $\Es$ are close to those of Biot on the rectangles and to those of $\EG$ on the duals. On rectangles the smaller error of $\EG$ therefore comes from the product of the affine parts. Among the Abaqus elements, CPS4I has nearly the same errors as Biot on the same meshes, while CPS8 is less accurate than the HVE with $\EG$ on the coarsest mesh and comparable on the others, for a similar number of dof. CPS4 locks and is not reported.

\begin{figure}[!htbp]
\centering
\includegraphics{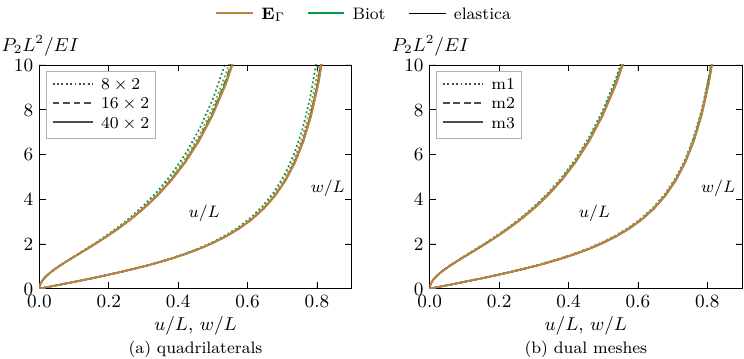}
\caption{Cantilever strip, load $P_2$: load against tip displacements.}
\label{fig:mattpaths}
\end{figure}

The paths of Fig.~\ref{fig:mattpaths} show the same ranking. Only the coarsest meshes with Biot separate visibly from the elastica, in the second half of the path.

\begin{figure}[!htbp]
\centering
\includegraphics{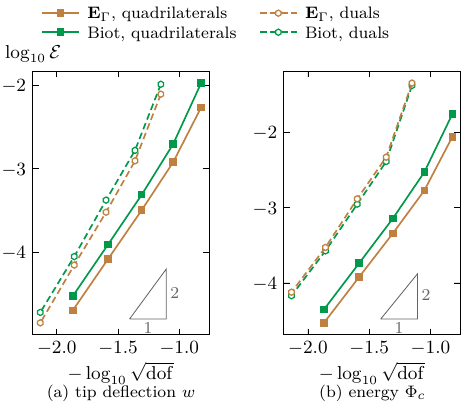}
\caption{Cantilever strip, load $P_2$ at $\lambda=10$: convergence.}
\label{fig:mattconv}
\end{figure}

Figure~\ref{fig:mattconv} shows the convergence at $\lambda=10$. All the curves have slope two. On rectangles $\EG$ is more accurate than Biot on both quantities. On the duals it is more accurate on the deflection, while the two curves of the energy are almost superposed.

\begin{figure}[!htbp]
\centering
\includegraphics{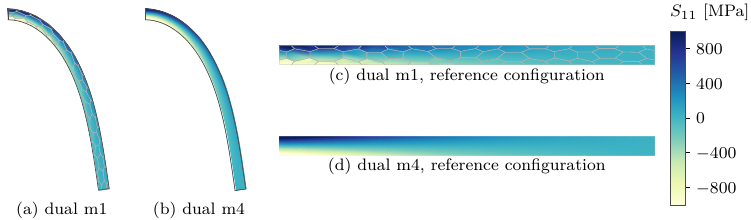}
\caption{Cantilever strip, load $P_2$ at $\lambda=10$, $\EG$: stress $S_{11}$ on (a), (b) the deformed configuration and (c), (d) the reference configuration. Colour scale clipped at the 2nd and 98th percentiles.}
\label{fig:mattmap}
\end{figure}

Figure~\ref{fig:mattmap} shows the stress $S_{11}$ at $\lambda=10$ on the duals m1 and m4. The coarse mesh already gives the distribution of the bending stresses along the strip, with jumps between the elements. On m4 the stress varies linearly through the depth and is visually continuous.

\begin{figure}[!htbp]
\centering
\includegraphics{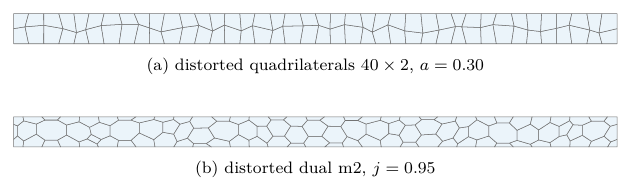}
\caption{Cantilever strip: distorted meshes, one of the three random meshes per level.}
\label{fig:distmeshes}
\end{figure}

The second load case is also solved at $\lambda=10$ on distorted meshes, with three random meshes per level (Fig.~\ref{fig:distmeshes}). The interior nodes of the $40\times2$ quadrilaterals, whose elements are squares, are moved in both directions by up to $a$ times their side. The distorted duals are generated by the grid of m2 with perturbation $j$.

Table~\ref{tab:distortion} gives the linear tip deflection for $\lambda=1$ and the mean error on $w$ at $\lambda=10$. On the quadrilaterals the error grows with the distortion, in the same way for the two measures, and follows the loss of linear deflection. The loss of accuracy comes therefore from the linear element. The duals are insensitive to the perturbation up to $j=0.95$.

\begin{table}[!htbp]
\centering
\caption{Cantilever strip, load $P_2$, distorted meshes: linear tip deflection for $\lambda=1$ and mean error on $w$ at $\lambda=10$.}
\label{tab:distortion}
\footnotesize\setlength{\tabcolsep}{5pt}
\begin{tabular}{llccc}
\toprule
 & & & \multicolumn{2}{c}{error on $w$ [\%]}\\
\cmidrule(lr){4-5}
mesh & distortion & $w_{lin}/L$ & $\mathbf{E}_\Gamma$ & Biot\\
\midrule
quadrilaterals $40\times2$ & none & 0.334 & $-0.054$ & $-0.072$\\
 & $a=0.15$ & 0.332 & $-0.089$ & $-0.11$\\
 & $a=0.30$ & 0.328 & $-0.25$ & $-0.28$\\
 & $a=0.45$ & 0.320 & $-0.59$ & $-0.64$\\
\addlinespace
dual m2 & $j=0$ & 0.329 & $-0.11$ & $-0.19$\\
 & $j=0.25$ & 0.330 & $-0.099$ & $-0.14$\\
 & $j=0.60$ & 0.330 & $-0.10$ & $-0.14$\\
 & $j=0.95$ & 0.330 & $-0.11$ & $-0.15$\\
\bottomrule
\end{tabular}
\end{table}

\FloatBarrier
\subsection{Roll-up of a cantilever}
\label{sec:rollup}
\begin{figure}[!htbp]
\centering
\includegraphics{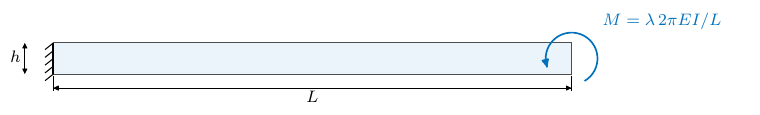}
\caption{Roll-up of a cantilever: geometry, constraint and load (depth magnified 6 times).}
\label{fig:rollupgeo}
\end{figure}

\begin{figure}[!htbp]
\centering
\includegraphics{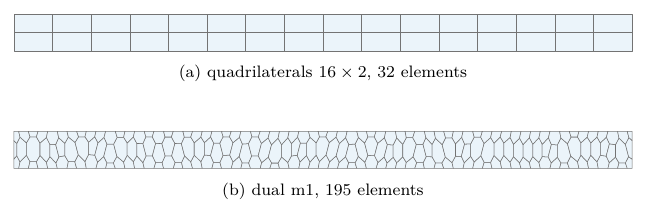}
\caption{Roll-up of a cantilever: coarsest meshes (depth magnified 6 times).}
\label{fig:rollupmeshes}
\end{figure}

A strip with the length, thickness and material of the previous test, but with depth $h=1$, is loaded at the free end by a couple $M=2\pi\lambda EI/L$, which rolls it into a full circle at $\lambda=1$ (Fig.~\ref{fig:rollupgeo}). The couple works on the least-squares rotation of the end section,
\begin{equation*}
\theta_f=\operatorname{atan2}\Big(\textstyle\sum_iw_i\,\vc{D}_i\times\bx_i,\ \sum_iw_i\,\vc{D}_i\cdot\bx_i\Big),
\end{equation*}
where $w_i$ are the tributary lengths of the section nodes and $\vc{D}_i$ their initial positions relative to the weighted centroid, and its load stiffness enters the tangent matrix. According to beam theory, with the axial and shear deformations neglected, the strip remains a circular arc and the tip centroid moves by
\begin{equation*}
\frac{u}{L}=\frac{\sin\theta}{\theta}-1,\qquad \frac{v}{L}=\frac{1-\cos\theta}{\theta},\qquad \theta=2\pi\lambda .
\end{equation*}
The dual meshes m1 and m2 are generated by the $64\times2$ and $100\times2$ grids, and Fig.~\ref{fig:rollupmeshes} shows the coarsest mesh of each family.

\begin{figure}[!htbp]
\centering
\includegraphics{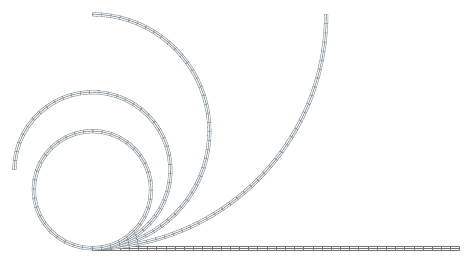}
\caption{Roll-up of a cantilever: configurations of the $40\times2$ mesh with $\EG$ at $\lambda=0$, $0.25$, $0.5$, $0.75$ and $1$ (true scale).}
\label{fig:rollupdef}
\end{figure}

Figure~\ref{fig:rollupdef} shows the configurations of the $40\times2$ mesh up to the closed circle. Both measures follow the full rotation without special treatment, since $\EG$ contains no angle and the Biot measure contains it only through the periodic rotation tensor.

Table~\ref{tab:rollup} gives the largest error of the tip centroid at $\lambda=0.25$, $0.5$, $0.75$ and $1$. On the rectangles the error of Biot is about two to three times that of $\EG$. With 16 elements along the axis the rotation changes by more than $20^\circ$ within an element at $\lambda=1$, and this is the range in which the two kinematics differ. On the duals the two errors are close and decrease slowly from m1 to m2, which have the same two cells through the depth.

\begin{table}[!htbp]
\centering
\caption{Roll-up of a cantilever: largest error $|(u,v)-(u,v)_{\mathrm{exact}}|/L$ of the tip centroid.}
\label{tab:rollup}
\footnotesize\setlength{\tabcolsep}{6pt}
\begin{tabular}{lrrcc}
\toprule
mesh & elements & dof & $\mathbf{E}_\Gamma$ & Biot\\
\midrule
quadrilaterals $16\times2$ & 32 & 102 & $2.3\times10^{-2}$ & $4.9\times10^{-2}$\\
quadrilaterals $40\times2$ & 80 & 246 & $2.2\times10^{-3}$ & $7.5\times10^{-3}$\\
quadrilaterals $80\times2$ & 160 & 486 & $8.2\times10^{-4}$ & $1.4\times10^{-3}$\\
dual m1 & 195 & 1040 & $2.3\times10^{-2}$ & $2.5\times10^{-2}$\\
dual m2 & 303 & 1616 & $1.8\times10^{-2}$ & $2.0\times10^{-2}$\\
\bottomrule
\end{tabular}
\end{table}

\begin{figure}[!htbp]
\centering
\includegraphics{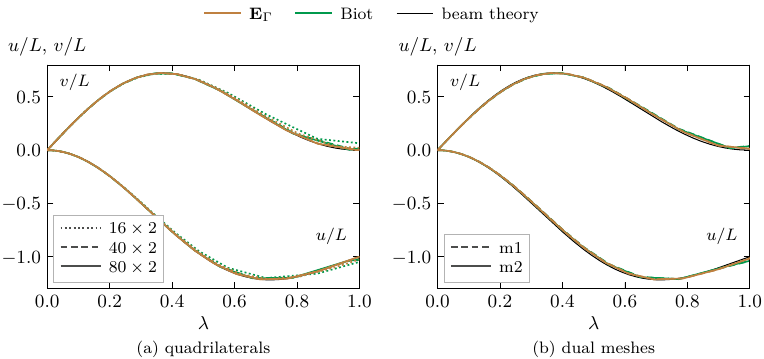}
\caption{Roll-up of a cantilever: tip displacements against the load multiplier.}
\label{fig:rolluppaths}
\end{figure}

In Fig.~\ref{fig:rolluppaths} only the $16\times2$ rectangles move visibly away from the solution of beam theory in the second half of the path, and more with Biot than with $\EG$. The other rectangles follow it up to the closed circle, and the duals deviate slightly in the second half of the path.

\begin{figure}[!htbp]
\centering
\includegraphics{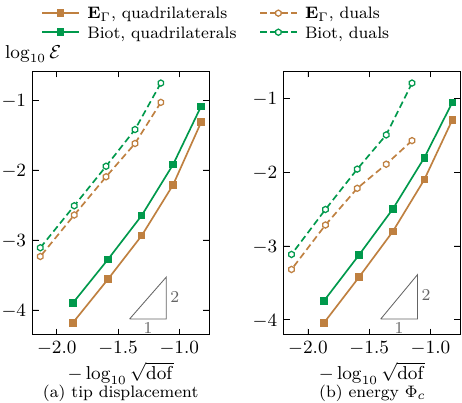}
\caption{Roll-up of a cantilever at $\lambda=0.5$: convergence.}
\label{fig:rollupconv}
\end{figure}

Figure~\ref{fig:rollupconv} shows the convergence at $\lambda=0.5$. All the curves have slope two, and the curve of $\EG$ lies below that of Biot on both families of meshes and for both quantities.

\FloatBarrier
\subsection{Shallow arch}
\label{sec:arch}
\begin{figure}[!htbp]
\centering
\includegraphics{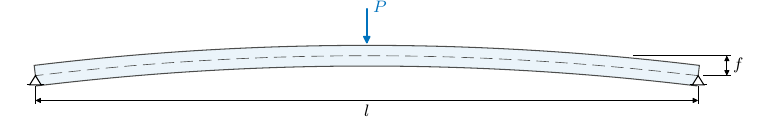}
\caption{Shallow arch: geometry, constraints and load (true scale).}
\label{fig:archgeo}
\end{figure}

\begin{figure}[!htbp]
\centering
\includegraphics{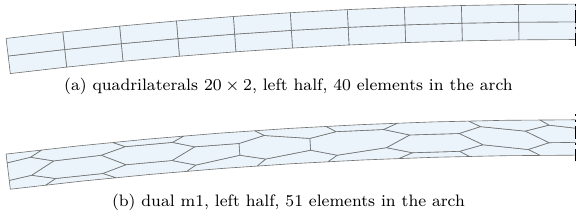}
\caption{Shallow arch: coarsest meshes, left half (true scale).}
\label{fig:archmeshes}
\end{figure}

The circular arch of Yaw et al.~\cite{Yaw2009} has a centreline radius $R=10581.6$, span $l=2540$, rise $f=76.48$, depth $79.2$ and thickness $25.4$, with $E=68948$ and $\nu=0$. It is hinged at the centreline nodes of the end sections and loaded at the crown by a point force $P$ [kN], whose vertical displacement $\delta$ is monitored (Fig.~\ref{fig:archgeo}). The path has an upper limit point A and a lower limit point C. The reference is the Abaqus solution reported by Nale et al.~\cite{Nale2024}, with 67650 dof of CPS4 elements. The dual meshes m1, m2 and m3 are generated by grids with two cells through the depth and 16, 32 and 64 cells along the arch, and Fig.~\ref{fig:archmeshes} shows the coarsest meshes. The quadrilaterals are slightly tapered, and the element with $\EG$ is close to the mixed finite element with bilinear interpolation without being identical to it.

\begin{figure}[!htbp]
\centering
\includegraphics{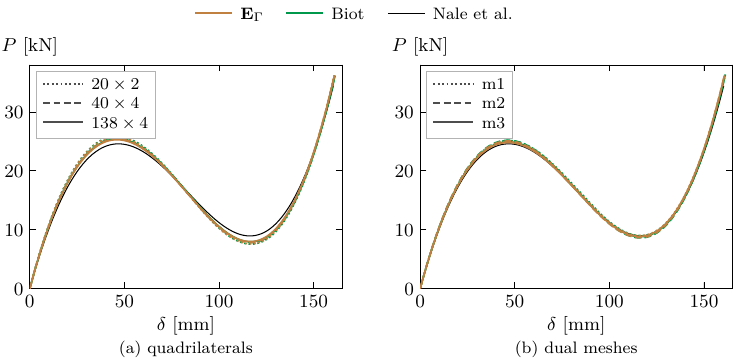}
\caption{Shallow arch: load against crown deflection.}
\label{fig:archpaths}
\end{figure}

In Fig.~\ref{fig:archpaths} every mesh reproduces the snap-through, and the curves of the two measures are superposed. The duals are close to the reference along the whole path, while on the quadrilaterals the difference is concentrated around the two limit points.

Table~\ref{tab:arch} gives the loads at the limit points. Biot gives a slightly higher $P_A$ than $\EG$ on every mesh, a difference that does not decrease with the mesh and comes from the two constitutive laws. The duals are closer to the reference than the quadrilaterals at both limit points, even with the 51 elements of m1. With point hinges each support carries the thrust of the arch in a single node, and the limit loads are sensitive to the mesh at the supports. Refining the elements through the depth lowers $P_A$, so that the reference itself depends on the mesh near the supports.

\begin{table}[!htbp]
\centering
\caption{Shallow arch: loads [kN] at the limit points A and C, and first multiplier [kN] of the quadratic ($\lambda_Q$) and linearised ($\lambda_L$) buckling problems along the linear fundamental path.}
\label{tab:arch}
\footnotesize\setlength{\tabcolsep}{4pt}
\begin{tabular}{lrrcccccc}
\toprule
 & & & \multicolumn{2}{c}{$\mathbf{E}_\Gamma$} & \multicolumn{2}{c}{Biot} & \multicolumn{2}{c}{buckling, $\mathbf{E}_\Gamma$}\\
\cmidrule(lr){4-5}\cmidrule(lr){6-7}\cmidrule(lr){8-9}
mesh & elements & dof & $P_A$ & $P_C$ & $P_A$ & $P_C$ & $\lambda_Q$ & $\lambda_L$\\
\midrule
quadrilaterals $20\times2$ & 40 & 126 & 25.76 & 7.60 & 25.87 & 7.57 & 50.89 & 79.72\\
quadrilaterals $40\times4$ & 160 & 410 & 25.44 & 7.87 & 25.55 & 7.84 & 50.25 & 79.00\\
quadrilaterals $138\times4$ & 552 & 1390 & 25.31 & 7.99 & 25.42 & 7.96 & 49.98 & 78.81\\
dual m1 & 51 & 272 & 25.02 & 9.01 & 25.16 & 8.99 & 49.40 & 81.61\\
dual m2 & 99 & 528 & 25.08 & 8.66 & 25.21 & 8.62 & 49.53 & 80.19\\
dual m3 & 195 & 1040 & 24.82 & 8.86 & 24.95 & 8.82 & 49.00 & 80.11\\
\midrule
reference~\cite{Nale2024} & & 67650 & $24.6$ & $8.95$ & & & & \\
\bottomrule
\end{tabular}
\end{table}

The last two columns of Table~\ref{tab:arch} give the first multipliers of the quadratic and linearised buckling problems along the linear fundamental path. The snap-through is governed by the nonlinearity of the fundamental path, and both multipliers overestimate $P_A$. The quadratic problem, which accounts for the pre-buckling displacements, reduces the overestimate considerably on every mesh.

\FloatBarrier
\subsection{Tapered perforated cantilevers}
\label{sec:tapered}
\begin{figure}[!htbp]
\centering
\includegraphics{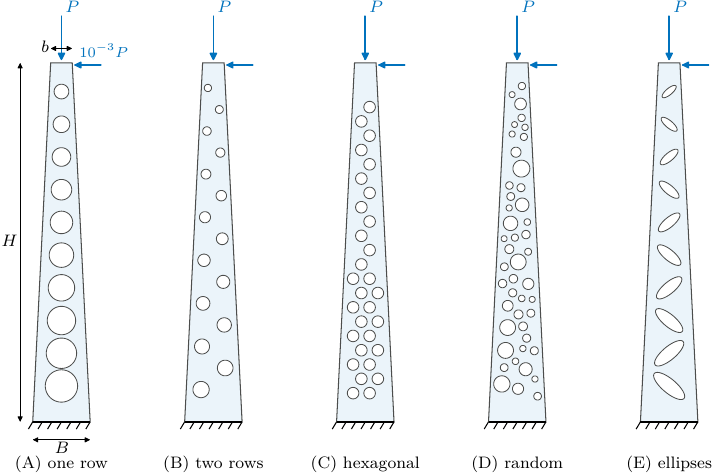}
\caption{Tapered perforated cantilevers: geometry, constraint and loads of the five layouts.}
\label{fig:tapgeo}
\end{figure}

Five cantilevers of height $H=100$, which taper from a width $B=16$ at the base to $b=6$ at the top, differ in the layout of their holes (Fig.~\ref{fig:tapgeo}). Layout (A) has ten holes on the axis, with radius $0.3$ times the local width, and layout (B) has fifteen holes in two staggered rows, with radius $0.15$ times the local width. Layout (C) has thirty holes of radius $1.6$ on a triangular lattice of spacing $4.6$, and layout (D) has 46 holes with random centres and radii between $0.8$ and $2.4$. In both, the ligaments between the holes and to the boundary are at least $0.8$ wide. Layout (E) has ten elliptical holes with semi-axes $0.36$ and $0.13$ times the local width, inclined alternately at $\pm40^\circ$. The material has $E=1$, $\nu=0.3$ and $t=1$. The base is clamped and the top is compressed by a force $P$ distributed uniformly on its width. In the path-following analyses a transverse force $10^{-3}P$ is added at the top as an imperfection, and $v$ is the transverse displacement of the top, averaged on its nodes.

\begin{figure}[!htbp]
\centering
\includegraphics{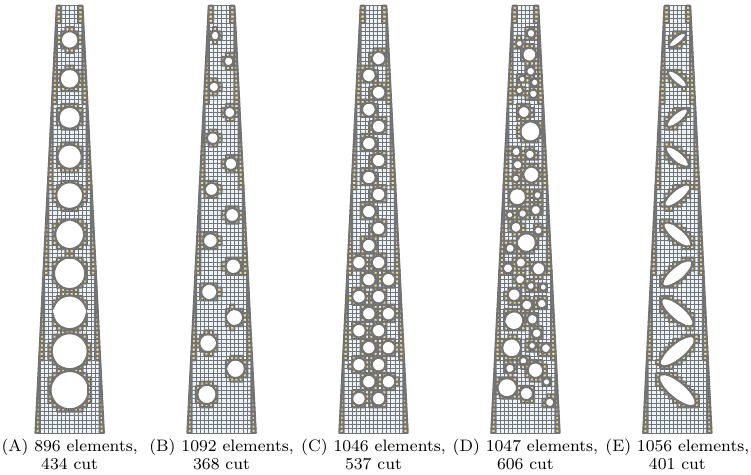}
\caption{Tapered perforated cantilevers: grids with $h=1$, cut elements highlighted.}
\label{fig:tapmeshes}
\end{figure}

The meshes are obtained by cutting a regular grid of squares of side $h$ with the boundary of the column and with the holes, without a mesh generator (Fig.~\ref{fig:tapmeshes}). Each hole is replaced by the polygon through its intersections with the grid lines and through further points that divide each arc between two consecutive intersections into equal angular steps of at most $30^\circ$, with fewer steps where a chord would be shorter than $0.3h$. Edges shorter than $0.15h$ are collapsed, pieces smaller than $0.12h^2$ are merged with the neighbour that shares the longest edge, and every node that lies on an edge of an adjacent element becomes a vertex of that element. No element is subdivided or triangulated.

The grids have $h=1$, $0.5$ and $0.25$, with 896 to 16002 elements and 2296 to 33592 dof. The elements have three to seven vertices, and up to 254 elements of a grid are non-convex. On the grids with $h=1$ between $34\%$ and $58\%$ of the elements are cut by the boundary or by the holes. For comparison, quadrilateral meshes of size $h$ with the exact holes are generated by Gmsh~\cite{Geuzaine2009}, with 2386 to 35828 dof.

The reference solutions are computed on conforming meshes of eight-node quadrilaterals with the exact holes, generated by Gmsh with element sizes $0.8$ and $0.4$. The paths are computed with Abaqus~\cite{Abaqus2020} on the meshes of size $0.8$, with CPS8 elements and the constitutive law of Eq.~\eqref{eq:constitutive}. The critical load of the linearised problem depends on the strain measure through the second variation that forms the geometric stiffness. The eigenvalue analysis of Abaqus is based on a different strain measure, and the reference critical load is therefore computed with eight-node displacement elements and the second variation of the Green--Lagrange strain, to which $\EG$ converges. It is computed on the meshes of size $0.4$ and changes by less than $0.04\%$ on those of size $0.8$.

Table~\ref{tab:tapered} gives the reference critical load $\lambda_L$ of the linearised problem and the load at $v=0.25H$, with the errors of $\EG$ on the three grids. For every layout and every size the critical load is more accurate on the cut grids than on the quadrilaterals, with the same number of dof or fewer. The errors of the load at $v=0.25H$ are close to those of the critical load on every grid.

\begin{table}[!htbp]
\centering
\caption{Tapered perforated cantilevers: reference critical load $\lambda_L$ of the linearised problem and load $P$ at $v=0.25H$, and errors [\%] of $\EG$ on the cut grids and on quadrilateral meshes.}
\label{tab:tapered}
\footnotesize\setlength{\tabcolsep}{3.5pt}
\begin{tabular}{lrcrrrrrrcrrr}
\toprule
 & & \multicolumn{7}{c}{critical load $\lambda_L$} & \multicolumn{4}{c}{load $P$ at $v=0.25H$}\\
\cmidrule(lr){3-9}\cmidrule(lr){10-13}
 & & & \multicolumn{3}{c}{cut grids, $h=$} & \multicolumn{3}{c}{quadrilaterals, $h=$} & & \multicolumn{3}{c}{cut grids, $h=$}\\
\cmidrule(lr){4-6}\cmidrule(lr){7-9}\cmidrule(lr){11-13}
layout & holes & $10^2\lambda_L$ & 1 & 0.5 & 0.25 & 1 & 0.5 & 0.25 & $10^2P$ & 1 & 0.5 & 0.25\\
\midrule
(A) & 10 & 2.8898 & 1.07 & 0.27 & 0.05 & 1.70 & 0.45 & 0.13 & 2.976 & 1.07 & 0.27 & 0.04\\
(B) & 15 & 2.6655 & 0.77 & 0.75 & 0.19 & 2.40 & 0.98 & 0.28 & 2.736 & 0.61 & 0.79 & 0.18\\
(C) & 30 & 2.7004 & 0.87 & 0.74 & 0.17 & 2.09 & 0.90 & 0.28 & 2.771 & 0.99 & 0.78 & 0.16\\
(D) & 46 & 2.4476 & 0.68 & 0.98 & 0.30 & 2.68 & 1.56 & 0.50 & 2.488 & 0.80 & 1.05 & 0.28\\
(E) & 10 & 3.0804 & 0.61 & 0.39 & 0.08 & 1.97 & 0.66 & 0.19 & 3.169 & 0.53 & 0.38 & 0.07\\
\bottomrule
\end{tabular}
\end{table}

\begin{figure}[!htbp]
\centering
\includegraphics{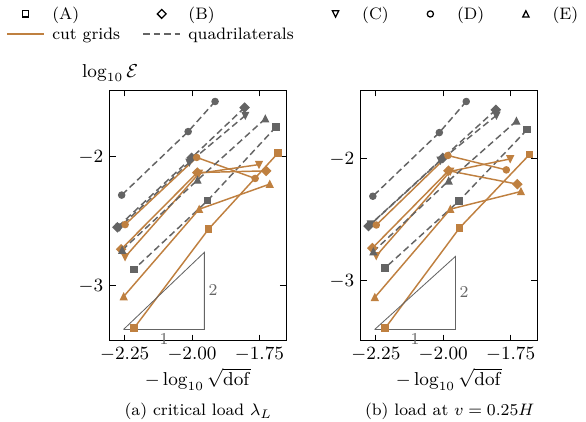}
\caption{Tapered perforated cantilevers: convergence of the critical load and of the load at $v=0.25H$ with $\EG$ on the cut grids and on quadrilateral meshes.}
\label{fig:tapconv}
\end{figure}

Figure~\ref{fig:tapconv} plots the same errors against the number of dof. The curves of the quadrilaterals are straight, with slope about two, and lie above those of the cut grids for every layout and every size. The curves of the cut grids are not straight. Between $h=1$ and $h=0.5$ the error changes little for layouts (B) and (C) and grows for (D), and from $h=0.5$ to $h=0.25$ all the layouts converge with order about two. On the coarsest grid $h$ exceeds the smallest holes or the narrowest ligaments of these three layouts, and the grid is not yet in the asymptotic range. The errors of panel (b) are nearly equal to those of panel (a). The Biot measure, compared with the critical load of its own second variation, has practically the same errors as $\EG$, and the first multiplier of the quadratic problem is slightly higher than $\lambda_L$.

\begin{figure}[!htbp]
\centering
\includegraphics{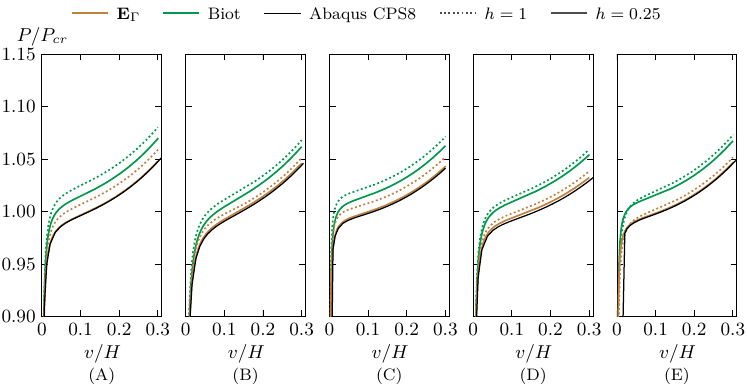}
\caption{Tapered perforated cantilevers: load against the transverse displacement of the top.}
\label{fig:tappaths}
\end{figure}

Figure~\ref{fig:tappaths} shows the paths up to $v=0.3H$, with the load divided by the reference critical load. After the bifurcation the load rises by a few per cent only, and the scale of the ordinate magnifies the differences between the curves. The paths of $\EG$ on the grids with $h=0.25$ cannot be distinguished from those of Abaqus, and those on the grids with $h=1$ run parallel to them, shifted by the error of their critical load. The Biot paths are slightly higher than those of $\EG$ on both grids, a difference of constitutive law.

\begin{figure}[!htbp]
\centering
\includegraphics{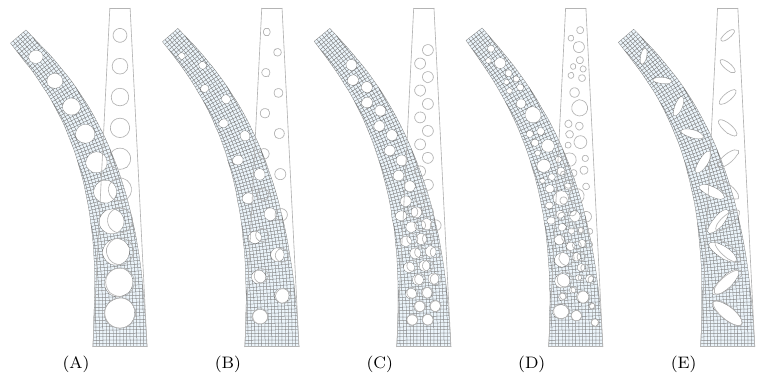}
\caption{Tapered perforated cantilevers: deformed grids with $h=1$ at $v=0.3H$, $\EG$, and undeformed outline.}
\label{fig:tapdef}
\end{figure}

Figure~\ref{fig:tapdef} shows the deformed grids with $h=1$ at $v=0.3H$. The grid lines remain smooth across the cut elements at the holes and along the inclined sides, where small and non-convex elements are adjacent to regular squares.

\begin{figure}[!htbp]
\centering
\includegraphics{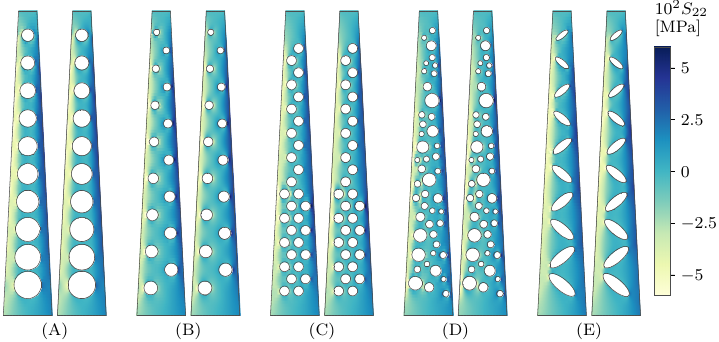}
\caption{Tapered perforated cantilevers: axial stress $S_{22}$ at $v=0.3H$, $\EG$, on the reference configuration; for each layout the grids with $h=1$ (left) and $h=0.25$ (right). Colour scale clipped at the 1st and 99th percentiles.}
\label{fig:tapmaps22}
\end{figure}

\begin{figure}[!htbp]
\centering
\includegraphics{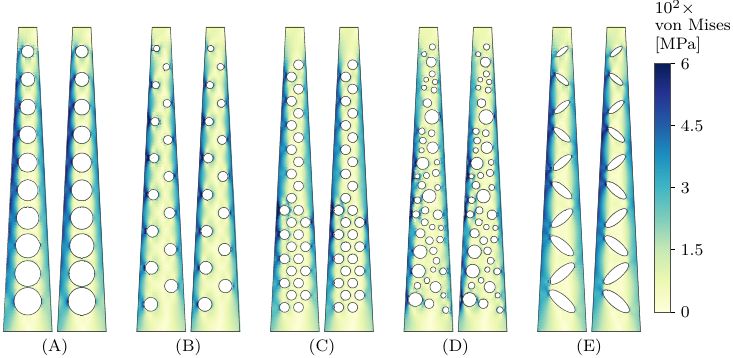}
\caption{Tapered perforated cantilevers: von Mises stress of $\bS$ at $v=0.3H$, $\EG$, on the reference configuration; for each layout the grids with $h=1$ (left) and $h=0.25$ (right). Colour scale clipped at the 99th percentile.}
\label{fig:tapmapvm}
\end{figure}

Figures~\ref{fig:tapmaps22} and~\ref{fig:tapmapvm} show the axial stress $S_{22}$ and the von Mises stress of $\bS$ at $v=0.3H$ on the reference configuration, on the grids with $h=1$ and $h=0.25$. The axial stress changes sign across the width, with compression on the concave side, and the ligaments between the holes and the boundary carry the bending stresses. The von Mises stress is largest at the edges of the holes closest to the boundary. The two grids give the same distribution. They differ mainly in the peak values at the edges of the holes, which depend on how closely the grid follows the holes.

\FloatBarrier
\section{Conclusions}
\label{sec:conclusions}

A Green--Lagrange strain measure computed from the element boundary has been proposed for hybrid virtual elements (HVEs) in total Lagrangian form. The deformation gradient is split into its mean, its affine part and a remainder. The mean follows from the divergence theorem and the affine part from an integration by parts with the zeroth moment of the enhanced virtual element spaces, and only the products of the remainder with itself and with the affine part are discarded. The work of the measure on divergence-free polynomial stresses is computed exactly from the edges. HVEs can therefore be used for geometrically nonlinear problems with neither a stabilisation nor a corotational frame, and with no displacement inside the element.

The measure keeps the stiffness and the rank of the linear element in the undeformed configuration, is objective, reproduces homogeneous deformations exactly and, with the exact trace and zeroth moment, is consistent to third order in the element size. Its generalised strains are quadratic in the nodal positions, so that the element has the structure of a total Lagrangian finite element, with a cubic mixed energy that also allows buckling analyses along the linear fundamental path to retain every term of the energy. On elements with four and five vertices it gives the same element as the full Green--Lagrange strain of the projected gradient.

The numerical tests confirm these properties. On the same discretisation the measure is more accurate than a Biot measure with the kinematics of corotational elements when the rotation varies within the element. The advantage of polygonal elements is clearest on domains of complex shape, which are meshed without a mesh generator by cutting a regular grid with the boundary and the holes. The resulting polygons, small and non-convex ones included, are neither subdivided nor triangulated. On these cut grids the critical loads and the post-buckling paths converge to those of conforming meshes of eight-node elements and are more accurate than on quadrilateral meshes of the same size.

The construction applies unchanged to polygons with any number of vertices and to stress modes of any degree. It can be used for the in-plane strains of hybrid virtual solid-shells, and the same split of the deformation gradient can be extended to three-dimensional brick and polyhedral elements, with the integrals on the edges replaced by integrals on the faces.

\section*{Acknowledgements}
FSL acknowledges financial support from the TOWARD project (Teaming up On knoWledge-based multirisk and climate Adaptation and mitigation, eneRgy transition and smart Development; Action 1.1.2), under the Italian National Programme Research, Innovation and Competitiveness for the Green and Digital Transition 2021--2027.

\section*{Data availability}
The code with which the numerical tests were run is openly available on GitHub at \url{https://github.com/francescoliguori/hvem-gnl-plane}, together with the input data of the tests. The other data that support the findings of this study are available from the corresponding author on reasonable request.

\section*{Declaration of generative AI and AI-assisted technologies in the writing process}
During the preparation of this work the authors used Claude (Anthropic) in order to improve the language and the organisation of the text and to assist in the preparation of figures and tables. After using this tool, the authors reviewed and edited the content as needed and take full responsibility for the content of the publication.

\bibliography{biblio}

\end{document}